\documentclass[11pt,a4paper]{article}
\usepackage[T1]{fontenc}
\usepackage{lmodern,amsmath,amssymb,amsthm,booktabs,graphicx}
\usepackage[margin=28mm]{geometry}
\usepackage[hidelinks]{hyperref}
\usepackage{microtype}
\newtheorem{theorem}{Theorem}[section]
\newtheorem{proposition}[theorem]{Proposition}
\newtheorem{lemma}[theorem]{Lemma}
\newtheorem{corollary}[theorem]{Corollary}
\theoremstyle{definition}
\newtheorem{definition}[theorem]{Definition}
\newtheorem{example}[theorem]{Example}
\newenvironment{restated}[2]{\par\medskip\noindent\begin{minipage}{\linewidth}%
  \textbf{#1~\ref{#2}.}\itshape}{\end{minipage}\par\medskip}
\newcommand{\exponentstatement}{For every sufficiently large even integer \(N\),
\[
 D_{0.737365562}(N)>6.408362\cdot10^{-9}H_N.
\]
In particular, the Goldbach proposition \(1+1.737365562\) holds.}
\newcommand{\mainstatement}{For every even integer \(N\ge E_7(14000)\), the number of distinct prime summands \(p\) in representations
\[
 N=p+rq,\qquad p,q\ \text{prime},\qquad
 r=1\ \text{or}\ r\ \text{prime},\qquad r\le q^{0.737365562}
\]
is greater than \(6.408362\cdot10^{-9}H_N\).}
\newcommand{\signedstatement}{For every even integer \(N\ge E_7(14000)\),
\[
 D_{0.699998}(N)>\frac{3439258}{10^{12}}\,H_N.
\]
In particular, \(N\) satisfies \(1+\alpha\) with \(\alpha=1.699998\).}
\newcommand{\globalstatement}{Every even integer \(N\ge4\) has \(D_{2499/2500}(N)>0\).}
\newcommand{\bandstatement}{The twelve-band bounds give
\(\displaystyle\liminf_{2\mid N\to\infty}D_{.7077}(N)/H_N>.00037139\).}
\newcommand{\explicitbandstatement}{Every even integer \(N\ge E_7(14000)\) satisfies
\(D_{.7077}(N)>.00036139H_N\).}
\newcommand{\companionstatement}{Every even integer \(N\ge E_7(14000)\) satisfies
\(D_{.708371}(N)>.00000863H_N\).}

\title{An explicit threshold for \(1+1.70\) in Goldbach's problem\\
and a bound for all even integers}

\author{
  {\normalsize Zihao Guo\textsuperscript{1,2}\quad
    Nero Ziyu Li\textsuperscript{3}\quad
    Zhengwang Luo\textsuperscript{4}\quad
    Zihao Shen\textsuperscript{5}\quad
    Ziang Yan\textsuperscript{6}}\\[0.8ex]
  {\footnotesize\begin{tabular}{@{}c@{}}
    \textsuperscript{1}Institute for Advanced Research, Great Bay University\\
    \textsuperscript{2}School of Mathematical Sciences, University of Science and Technology of China\\
    \textsuperscript{3}Department of Mathematics, Imperial College London\\
    \textsuperscript{4}Sichuan University\\
    \textsuperscript{5}Mathematical Institute, University of Oxford\\
    \textsuperscript{6}Institute of Social Science, University of Tokyo
  \end{tabular}}
}

\hypersetup{pdfauthor={Zihao Guo, Nero Ziyu Li, Zhengwang Luo, Zihao Shen, Ziang Yan}}
\date{}

\begin{document}
\maketitle

\begingroup
\renewcommand{\thefootnote}{}
\footnotetext[0]{\textit{Our Proof} is a public project.
Its website is \url{https://our-proof.com/goldbach}. For more information please
contact \href{mailto:shenzihao@xregion.ai}{shenzihao@xregion.ai}.
\newline\textit{Author emails}\enspace
Zihao Guo (\href{mailto:guozh@gbu.edu.cn}{guozh@gbu.edu.cn}),
Nero Ziyu Li (\href{mailto:ziyu.li2@unswalumni.com}{ziyu.li2@unswalumni.com}
and \href{mailto:liziyu@xregion.ai}{liziyu@xregion.ai}),
Zhengwang Luo (\href{mailto:luozhengwang@stu.scu.edu.cn}{luozhengwang@stu.scu.edu.cn}),
Zihao Shen (\href{mailto:zihao.shen@bnc.ox.ac.uk}{zihao.shen@bnc.ox.ac.uk}),
Ziang Yan (\href{mailto:zyan@iss.u-tokyo.ac.jp}{zyan@iss.u-tokyo.ac.jp}).}
\endgroup

\begin{abstract}
In the Li--Liu formulation \cite{liliu}, an even integer \(N\) satisfies \(1+\alpha\) if it can be written as \(N=p+rq\), where \(p\) and \(q\) are primes, \(r\) is either \(1\) or a prime, and \(r\le q^{\alpha-1}\).
For all sufficiently large even integers, we lower the best known unconditional exponent to \(1.699998\).
For this exponent, we give \(N_0=E_7(14000)\), the first explicit threshold known to us for a specified \(\alpha<2\).
Building on the global Chen theorem \cite{lishen}, we show that every even integer \(N\ge4\) satisfies \(1+1.9996\), an explicit uniform exponent below \(2\) appearing to be new.
\end{abstract}


\tableofcontents

\section{Introduction}\label{sec:introduction}
Chen's theorem allows one of the two summands in the binary Goldbach problem to have two prime factors. If these factors are \(r\le q\), how much smaller than \(q\) can one require \(r\) to be? Li and Liu \cite{liliu} measure the restriction by a parameter \(\alpha\) between \(1\) and \(2\). The value \(\alpha=1\) requires a prime remainder and \(\alpha=2\) permits every semiprime. Their unconditional theorem gives \(\alpha=1.9\) for all sufficiently large even integers. Chan \cite[Corollary~1.4]{chan} obtains \(\alpha=1.74816865\) and specifies that the threshold in that result is ineffective.

\begin{definition}
For \(0\le b\le1\), let \(D_b(N)\) count the primes \(p<N\) for which \(N-p\) is prime, or \(N-p=rq\) with primes \(r\le q\) and \(r\le q^b\). The Li--Liu exponent is \(\alpha:=1+b\); the factor exponent is \(b\).
Let \(D_{1,2}(N)\) count the primes \(p<N\) for which \(N-p>1\) has at most two prime factors counted with multiplicity.
Let \(B_b(N)\) count the primes \(p\) for which \(N-p=rq\) with primes \(q^b<r\le q\).

\end{definition}

Each composite remainder determines its ordered factorization uniquely, including the case of a square. A prime remainder corresponds to \(r=1\). Splitting the count by the smaller factor gives the exact identity
\begin{equation}\label{eq:split}
 D_b(N)=D_{1,2}(N)-B_b(N).
\end{equation}
The two terms have the same arithmetic normalization. With \(\ell\) ranging over primes, put
\[
 C_2:=\prod_{\ell>2}\left(1-\frac{1}{(\ell-1)^2}\right),\qquad
 C_N:= C_2\!\prod_{\substack{\ell\mid N\\ \ell>2}}\frac{\ell-1}{\ell-2},
 \qquad H_N:=\frac{C_NN}{(\log N)^2}.
\]
Here \(C_2\) is the twin-prime constant. All logarithms are natural.

\subsection{Main results}
Define \(E_1(t):=10^t\) and \(E_{j+1}(t):=10^{E_j(t)}\) for \(j\ge1\).
Our first result gives an explicit threshold for \(1+1.70\).
\begin{restated}{Theorem}{thm:signed-pointwise}
\signedstatement
\end{restated}
Since \(q>1\), the inequality \(r\le q^{0.699998}\) implies
\(r\le q^{0.70}\) with the same threshold. At \(N=E_7(14000)\)
we have \(C_N=4C_2/3\), so \(C_2>.65\) gives more than
\(2.98069\cdot10^{-6}N/(\log N)^2\) distinct prime summands.

Su and ChatGPT~\cite{su} obtain \(\alpha=1.73808\).
Wenqi Zhu~\cite[Theorem~1.3]{zhu} reports \(\alpha=1.70845\) for all sufficiently large even integers,
with an ineffective threshold. Starting from Zhu's twelve-band sieve,
we use a signed weight to distinguish the prime factors by size.
In eight double-marked sums a second application of Buchstab's identity
allows us to count a fourth prime factor with a positive sign.
For the excluded semiprimes we use a separate upper bound on the
sector \(q^{0.699998}<r\le q\). Both estimates are needed in the
final numerical comparison.

How much of the restriction on \(r\) survives all the way down to \(N=4\)?
The squarefree Chen estimates of Li and Shen~\cite{lishen} give a lower bound beyond the verified binary Goldbach range.
Section~\ref{sec:all-even-19996} estimates the contribution from \(q^{2499/2500}<r<q\) in the same weights.
\begin{restated}{Theorem}{thm:all-even-19996}
\globalstatement
\end{restated}
For example, \(100=79+3\cdot7\) meets the bound because \(3^3<7^2\), so \(\log_7 3<2/3<2499/2500\).

\begin{figure}[htbp]
\centering
\includegraphics[width=.67\linewidth]{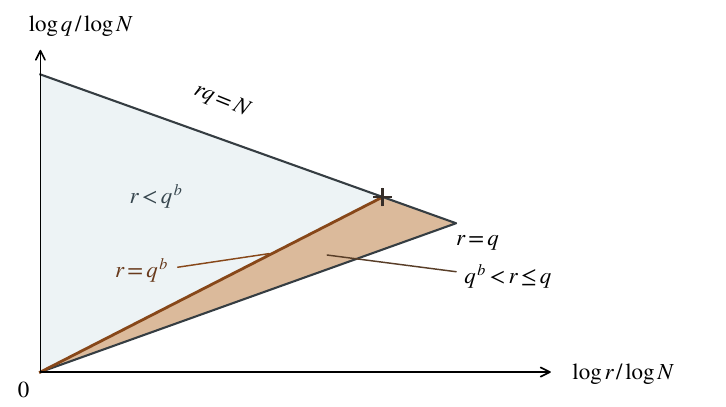}
\caption{Logarithmic sizes of the two prime factors for \(b=0.699998\). The shaded wedge adjacent to \(r=q\) contributes to \(B_b(N)\). The cross marks the intersection of \(r=q^b\) with \(rq=N\).}
\label{fig:angle}
\end{figure}

Figure~\ref{fig:angle} shows the part of the two-prime count removed in \eqref{eq:split}. Decreasing \(b\) widens that region. On the face \(rq=N\), the smaller factor runs from logarithmic size \(b/(1+b)\) up to \(1/2\), and the corresponding integral is
\[
 \int_{b/(1+b)}^{1/2}\frac{du}{u(1-u)}=\log(1/b).
\]
The width of the excluded region therefore enters the proof as a logarithm. 

The archive \texttt{analytic-proofs.zip} contains the expanded distribution and transfer
proofs, including the bounds for the two cusps and the prime-product constants.
The index in \texttt{threshold-supplement.zip} lists the numerical inputs, the checks
that recompute the integrals, and those that sum stored directed values. After
extracting this archive, run \texttt{python check.py} in its top directory.
It identifies the original sieve data by release and checksum. The prime-distribution estimates use the external all-conductor Dirichlet zero theorem in \cite[item~3]{zero}. Its proof has a Lean kernel check. The sieve and its numerical comparisons have paper proofs and separate arithmetic checks.
The supplement \path{sieve-170.zip} contains the signed coefficients,
the directed integration data and the independent eight-row totals.
After extraction, run \path{python verify.py} with Python 3.10 or later
to replay the fixed-weight comparison and the endpoint arithmetically.
Instructions for recomputing the eight rows from their integration
input are in its README.
For the shift \(2\), Wei's theorem~\cite[Theorem~1.1]{wei} gives a stronger
restriction on the smaller factor of \(p+2\). Section~\ref{sec:shifted-primes}
records the resulting corollary at the factor exponent \(0.699998\).

The numerical certificates and verification programs are available at
\url{https://github.com/Nero-17/goldbach-below-two}.

\section{Sieve estimates for \texorpdfstring{\(1+1.70\)}{1+1.70}}\label{sec:exponent}
The two counts in \eqref{eq:split} have the same singular factor \(C_N\),
so we can compare their coefficients directly. The eight-band and
twelve-band estimates supply the distribution and angular bounds for
the signed weight introduced in Section~\ref{sec:signed} at \(b=0.699998\).
\subsection{Counting Chen representations}\label{sec:lower}
\begingroup
\emergencystretch=3em

We estimate \(D_{1,2}(N)\) in units of \(H_N\). Throughout
Section~\ref{sec:exponent}, fix an even \(N\) with
\(\log N\ge10^{50}\) in the common range of the deep-column distribution,
ordinary-sieve and switched-sieve estimates of
Sections~\ref{sec:distribution} and~\ref{sec:transfer}, including the finite
error allowances there. These estimates hold for all sufficiently large
even \(N\). Section~\ref{sec:threshold} evaluates their common range.
The switched upper-sieve constant for a complete product of primes is
\(K:=6.76099103\), as calculated in Section~\ref{sec:upper}.

Divide \([.090,1)\) into eight intervals with endpoints
\[
 .090,\quad .152,\quad .176,\quad .196,\quad .212,\quad .218,\quad
 .234,\quad .292,\quad 1 .
\]
Each interval includes its left endpoint. If \(n=N-p>1\) is squarefree
and every prime divisor of \(n\) is at least \(N^{.090}\), let \(n_i\) count
the prime divisors \(r\) of \(n\) with \(\log r/\log N\) in interval
\(i\), numbered from \(0\). Define
\[
 10W(n):=8+2\mathbf1_{\{n_0=0\}}
    -\sum_{i=0}^7 c_i n_i
    +\sum_{i<j}c_{ij}n_i n_j+\sum_i c_{ii}\binom{n_i}{2}.
\]
Here \((c_0,\ldots,c_7):=(5,6,6,5,5,4,3,0)\). The nonzero pair coefficients are
\[
\begin{array}{c|rrrrrrrrrrrr}
ij&00&01&02&03&04&05&11&12&22&13&14&23\\ \hline
c_{ij}&2&3&3&2&2&1&2&2&2&1&1&1 .
\end{array}
\]
Set \(W(n):=0\) on the other integers. Write \([x]_+:=\max(x,0)\)
and let \(\Omega(n)\) count prime factors with multiplicity.

\begin{lemma}\label{lem:lower-integer-weight}
For every nonnegative deduction \(T(n)\) supported on squarefree
\(N^{.090}\)-rough integers \(n>1\),
\[
 D_{1,2}(N)\ \ge\
 \sum_{\substack{p+n=N\\p\ {\rm prime}}}\left(W(n)-T(n)
 -\mathbf1_{\{\Omega(n)\ge3\}}[W(n)-T(n)]_+\right).
\]
\end{lemma}
\begin{proof}
For one prime divisor the maximum of \(10W\) is \(10\). For two divisors
in bands \(i,j\) the change to the base term \(8+2\mathbf1_{\{n_0=0\}}\)
is \(c_{ij}-c_i-c_j\le0\), including \(i=j\). Thus a prime or semiprime
contributes at most one. For \(\Omega(n)\ge3\) the summand is
\(\min(W(n)-T(n),0)\). The integer \(1\) contributes zero.
\end{proof}

The first two terms in the formula for \(10W\) give two ordinary
rough-number counts with coefficients \(4/5,1/5\) and cutoffs
\(N^{.09},N^{.152}\). The remaining terms give seven negative single-prime
sums and twelve positive sums over unordered prime pairs. There are at
most \(2N/(N^{.090}-1)\) integers divisible by the square of a prime at least
\(N^{.090}\), by summation over the square divisor. Every rough integer under
consideration has at most eleven prime factors. These estimates pay for
removing the squarefree restriction in the ordinary sums.

\paragraph{Ordinary roots and complete products.}

Write \(A_+(s):=sF(s)/(2e^\gamma)\) and \(A_-(s):=sf(s)/(2e^\gamma)\)
for the linear-sieve functions. Here \(A_+=1\) up to \(3\), \(A_-=0\)
up to \(2\), and on their continuation intervals
\(A_\pm'(s)=A_\mp(s-1)/(s-1)\). At residual level \(N^L\) and cutoff
\(N^w\), the ordinary upper and lower estimates per unit of outer
logarithmic prime measure are
\[
 \frac4L\{A_+(L/w)-H(L/w)\},\qquad
 \frac4L\{A_-(L/w)+h(L/w)\},
\]
where \(H,h\) are lower bounds for the upper- and lower-sieve
improvements. The ordinary sieve gives the starting tables \(H=h=0\).
When \(L/w<2\), an upper bound may use the weaker cutoff \(N^{L/2}\).

The initial single-prime integrals use the total level exponent
\[
 v(t):=
 \begin{cases}
 \min\{(1+t)/2,\ 57/64-3t/2\},&t<57/224,\\
 1/2,&t\ge57/224 .
 \end{cases}
\]
For a single mark the residual exponent is \(v(t)-t\), and the outer
measure is \(dt/t\). For two marks \(t>u\) it is \(v(t)-t-u\), and the
measure is \(dt\,du/(tu)\). We retain the initial pair lower bound only
on whole boxes satisfying \(2t<v(t)\), \(t+2u<v(t)\), and
\(v(t)-t-u\ge.180\), with the strict interior margins in the certificate.
The first two inequalities check the full and complementary squares for
selecting the larger mark. Other positive boxes can be given the lower
bound zero. Each continuation retains the chosen total level and selected
group. In a same-band diagonal box the ordered region occupies half the
square. Repeated prime divisors have already been charged.

The two rough roots together contribute more than \(11.41408311125984\).
The first uses \(4A_-(\nu/.090)/\nu\), where \(\nu:=249/448-10^{-15}\).
The second uses the certified bound \(7.16626001\), including its
third-stage and principal fourth-stage improvements. The 26 ordinary
iterations use 17 actions, switched price \(6.77428\), and price
\(8.0001\) on the exceptional negative fifth region. With all coefficients
of \(W\) included, the directed bound for the two rough roots minus the
single-mark upper bounds plus the pair lower bounds is
\[
 \frac{197261013821460450637420350942137}
      {38906249999999930000000000000000}>5.07016260424638.
\]
At common grid points one takes the smaller of the adjacent lower bounds.
The delay equation is integrated with numerator and denominator bounded
separately on each interval of length \(1/128000\).
\texttt{eight-band-roots.py} specifies the outer rectangles and their
directed sums.

For a band multiset \(P\), let \(D_P(x)\) be the convolution of its
functions \(\mathbf1_{[l_i,u_i)}(t)/t\), divided by the product of the
factorials of the band multiplicities. Multiplication by \(x=\sum t_j\)
cancels one denominator at a time, giving
\[
 xD_P(x)=\sum_{i\in\operatorname{supp}P}
     \int_{x-u_i}^{x-l_i}D_{P-\{i\}}(y)\,dy
 \qquad (|P|\ge2).
\]
The multiplicity of \(i\) cancels against its factorial. There are 312
positive-weight types of ranks 3 through 11 whose supports reach \(1\)
from below. In the mesh of width \(1/3000\) all knots are mesh points.
The recursion bounds the second derivative on each open cell by
differentiating its right-hand side twice. A one-factor density uses
its one-sided endpoint values. The resulting trapezoid enclosures give
\[
 6.761713\sum_P[W(P)]_+D_P(1)<3.03380067 .
\]
The complete-product upper bound applies to each nonnegative coefficient.
The interval recursion and all cellwise error bounds are specified in
\texttt{score-density.py}. A combined allowance of \(10^{-4}H_N\)
covers the ordinary root transfer, square exceptions, complete-product
estimates and replacement of the actual radial coordinate by \(1\).
The resulting initial coefficient exceeds \(2.03626193\).

\paragraph{Changing the marked roots.}

For a product \(B\) of specified primes, let \(Q_B(z)\) count primes
\(p<N\) for which \(B\mid N-p\) and \((N-p)/B\) has no prime divisor
below \(z\). For \(z_1<z_2\), separation by the least remaining prime gives
\[
 Q_B(z_2)=Q_B(z_1)-\sum_{z_1\le r<z_2}Q_{Br}(r).
\]
Thus a negative marked term can be improved by a lower bound for its
children. A new sum can use a new level satisfying its full and
complementary square inequalities and the factorization constraints of
the finite distribution estimate. Among alternatives for the same parent
box one takes the best complete bound once.

For one new mark of relative exponent \(u\) the child-to-parent
normalization has measure \(du/[u(1-u)]\). For two marks the measure is
\(du\,dv/[uv(1-u-v)]\). The factors \(1-u\) and \(1-u-v\) are the
fractions of the residual level exponent left after taking out the marks.
We use the feedback formulas of S.~Chan, \emph{Theorem (1+1.75) on the
Goldbach Conjecture}, Appendix E, on finite feedback for positive marked
families. The finer mesh, of width \(1/200\), uses 106 original actions
and 161 further one-step choices. In a new one-step choice with parameters
\(s,q\), put \(l:=\max(2,q(1-1/s))\). Its constant term is bounded
below by
\begin{align*}
 &-\int_3^q\frac{\log(t-2)}{t-1}\,dt
 +\frac12\int_l^{q-1}\log(v-1)
                       \left(\frac1v+\frac1{q-v}\right)\,dv\\
 &\quad-\frac{6.761713}{8}
  \max\left(\frac{70893}{125000},\frac1{2s-3}\right)
  \big((s+q)\log(q/s)-2(q-s)\big).
\end{align*}
Indeed the switched triple has relative exponents
\(1/q<u_1<u_2<u_3<1/s\) and parent parameter at least \(2\).
The argument of its Buchstab function is at least \(2s-3\). Integrating
in \(u_1,u_3\) and then in \(u_2\) gives the factor on the last line.
The singleton feedback on a cell \([d,e]\subset[l,q-1]\) has mass
\(\tfrac12\log(e(q-d)/(d(q-e)))\). All 40 updates use the previous
generation, with a \(10^{-6}\) deduction on each new candidate.
Chan's numerical supplement supplies the original actions and the cost
decompositions in records 0026 and 0451. The fixed new parameter pairs
are in \texttt{r012-choices.json}.

The initial root improvements add \(0.0026314586008\) after a deduction
of \(0.000002\). This includes \(0.002316958862/5\) from the fifth stage,
which will be replaced below. Splitting the negative mark in band 0 and
the four positive pairs \(00,01,02,03\) adds \(0.010836791-0.00005\).
The remaining admissible pair-level changes add
\(2978757556397/(125\cdot10^{14})-0.00001\). The child of the second
exit adds \(0.00020576637283\). The fifth-stage terminal on the branch
passing the old second test adds
\(340816727113659923/(625\cdot10^{18})-0.000002\).
Repricing the complete types adds \(3.03380067(1-K/6.761713)\).
Together with the initial coefficient these terms exceed
\(2.050981482066\). The 40-generation improvements on single bands
1 through 6 and pairs \(04,05,11,12,22,13,14,23\) add
\(259414059398127/10^{17}-0.00001\), giving a lower bound greater than
\(2.053565622659\). On the five roots excluded from that sum, a second
least-prime splitting and the improved ordinary tables add
\(0.003294072877721207\) after three separate allowances of \(0.00001\).
The underlying root integrals are specified in
\texttt{r012-buchstab-total.py}, \texttt{r012-dense-one.py} and
\texttt{r013-five-roots.py}. The combination with the second splitting
is in \texttt{r013-combined.py}.

The first change of integer weight subtracts \(1/20\) for each selected
triple of type \(001\) or \(002\). There are 1243 and 595 selected boxes
respectively, of side \(0.002\). If \(k\) triples are selected on an
integer and \(m:=\binom{n_0}{2}(n_1+n_2)>0\), then
\[
 [W]_+-[W-k/20]_+=\min([W]_+,k/20)
        \ \ge\ k\min(1/20,[W]_+/m).
\]
When \(m=0\) the saving is zero. This pays each triple only its share of
the complete-product charge. Subtracting the ordinary upper price of
the new negative marked roots and another \(0.00001\) leaves
\(0.000382849765425\). The selected boxes and the residual convolutions
are specified in \texttt{r013-triple-corners.py}. The coefficient after
the five-root and triple corrections is at least \(2.057242545302146207\).

\paragraph{Two lower-sieve integrals.}
Two small changes in the estimates for the same integer weight affect the final decimal places. The first takes place at the unmarked root with sifting limit \(N^{0.152}\). The second concerns an upper bound for the cost of three specified prime divisors. The two contributions have different coefficients and different signs in the original sieve.

Write \(t_1>\cdots>t_5\) for the logarithms of the ordered primes divided by \(\log N\), and \(S_j:=t_1+\cdots+t_j\). At this root the third, fourth and fifth choices of distribution level are the admissible caps \(C_3,C_4,C_5\) of the ordered sieve \cite[Appendix~I]{chan}. For a fifth cap larger than its parent, the gain in the continuous lower bound is
\begin{equation}\label{eq:fifthintegral}
 4\int
 \frac{dt_1\cdots dt_5}{t_1t_2t_3t_4t_5^2}
 \int_{C_4}^{C_5}
      -\overline F'\!\left(\frac{C-S_5}{t_5}\right)\frac{dC}{t_5}.
\end{equation}
Here \(\overline F\) is the ordinary upper linear-sieve function divided by \(2e^\gamma\). The domain satisfies \(t_1+3t_2<249/448\) and \(S_3+3t_4<C_3\). The latter inequality gives \((C_4-S_5)/t_5>1\) since \(t_5<t_4\) and \(C_4\ge C_3\).

Take complete interior boxes of side \(1/2400\). Require their first four coordinates to lie in different \(1/400\) intervals and their first coordinate to end at or below \(0.150\). The other contributions used below come from the top slice and from boxes with equal coarse interval indices. These regions have disjoint interiors. To choose the cap on a whole fine box, evaluate the admissible subset sums with the piecewise linear function
\[
 t\longmapsto\min\left\{\frac{1+t}{2},\,\frac{32-34t}{39},\,
                      \frac{57}{64}-\frac32t\right\}.
\]
An interval minimum occurs at an endpoint. Its maximum occurs at an endpoint or at \(25/128\), where the value is \(153/256\). For the parent cap take an upper bound over every subset whose conditions can hold anywhere on the box. For the child cap take a lower bound using only subsets containing the fifth coordinate and passing every condition throughout the box. There are at most \(16\) such subsets. Integrate from the parent upper bound to the child lower bound whenever the latter is larger. As \(-\overline F'\ge0\), each retained cap interval gives a lower bound for \eqref{eq:fifthintegral}.

For reproducibility, define \(A_+(s):=s\overline F(s)\) and \(A_-(s):=s\overline f(s)\), where \(\overline f\) has the same normalization as \(\overline F\). The initial values are \(A_+=1\) up to \(3\) and \(A_-=0\) up to \(2\) in the range \(s\ge1\). On the subsequent intervals the delay equations give \(A_\pm'(s)=A_\mp(s-1)/(s-1)\), hence for \(s>3\),
\[
 -\overline F'(s)=\frac{A_+(s)}{s^2}-\frac{A_-(s-1)}{s(s-1)}.
\]
Use an outward-rounded mesh of width \(1/16384\) for the nondecreasing numerators \(A_\pm\). On a derivative cell \([d,e]\subset[3,8]\) of width \(1/256\), the positive term is bounded below by \(A_+(d)/e^2\) and the term being subtracted is bounded above by \(A_-(e-1)/(d(d-1))\), with the respective directed endpoints. Take the maximum of zero and this difference. Replacing these bounds by their successive running minima gives a nonincreasing lower step function. On \([1,3]\) use the exact formula \(1/s^2\), and above \(8\) use zero. Evaluate the lower step function at the largest possible argument on each box. The remaining denominator \(t_1t_2t_3t_4t_5^3\) is replaced by its upper endpoint.

Each box contributes an integer obtained by rounding down in units of \(10^{-17}\). Summing by the lower mesh index of \(t_1\) gives
\begin{center}
\begin{tabular}{@{}rr@{}}
\toprule
Indices of the first coordinate & Integer subtotal\\
\midrule
\(4\)--\(290\)   & \(13\,469\,974\,696\,786\)\\
\(291\)--\(315\) & \(23\,622\,314\,498\,431\)\\
\(316\)--\(335\) & \(49\,968\,422\,011\,013\)\\
\(336\)--\(347\) & \(50\,531\,818\,099\,408\)\\
\(348\)--\(359\) & \(65\,315\,223\,633\,569\)\\
\midrule
Total & \(202\,907\,752\,939\,207\)\\
\bottomrule
\end{tabular}
\end{center}
There are also \(4977\) top boxes and \(18685\) tied coarse boxes. Integrating over each admissible ordering yields at least \(317417617943506443189/2^{79}\) from these boxes. Together the two terms exceed \(0.002554200928683335\). The older bound used for this same integral was \(0.002316958862\). Only one fifth of the increase enters \(D_{1,2}(N)/H_N\), the coefficient of the unmarked root.

For the second integral, fix the total distribution level of the three marked primes.
On a retained box, let \(x,y,z\) be the logarithms of three marked primes divided by \(\log N\). The exponent \(\lambda\) of the total distribution level is fixed. For the actual primes the remaining level has exponent \(L:=\lambda-x-y-z\). Write \(X,Y,Z\) for the upper endpoints of the three intervals. If \(h\) is the lower bound used throughout this box for the upper-sieve defect, the cost charged to the negative weight is at most \(4(1-h)/(20L)\) times the measure \(dx\,dy\,dz/(xyz)\). Here the upper sieve is used in its initial range, with \(L/0.09\le3\). The preceding estimate had bounded this cost by replacing \(L\) throughout the box by its minimum.

Since \(L-L_{\min}=(X-x)+(Y-y)+(Z-z)\), the cost saved at each point is at least the same measure times
\[
 \frac{4(1-h)}{20L_{\max}^2}
  \bigl((X-x)+(Y-y)+(Z-z)\bigr).
\]
On a box of side \(0.002\), the volume average of the last factor in parentheses is \(0.003\). The same average holds on a half box ordered in two equal-band coordinates by symmetry. Bound \(1/(xyz)\) below by \(1/(XYZ)\), integrate the linear function, and round down the answer separately on each box in units of \(10^{-15}\). The \(1243\) boxes with band indices \(001\) contribute \(66575405609\) units and the \(595\) boxes with indices \(002\) contribute \(31233587198\) units. Retaining an additional \(10^{-5}H_N\) for finite errors, the two changes together increase the lower bound for \(D_{1,2}(N)/H_N\) by
\begin{align*}
 &\frac15\left(\frac{202907752939207}{10^{17}}+
       \frac{317417617943506443189}{2^{79}}-0.002316958862\right)
 \\[-1pt]&\hspace{28mm}{}+0.000097808992807-0.00001.
\end{align*}
The first summand re-evaluates an unmarked positive term. The last two re-evaluate only the previously charged marked upper bound on the same \(1838\) boxes.

\begin{proposition}\label{prop:lower-chen-total}
For every even \(N\) in this common range,
\[
 D_{1,2}(N)>2.05987786939020877659\,H_N .
\]
\end{proposition}
\begin{proof}
First remove the positive pair weight \(1/10\) on the \(14\) strip with
band-1 coordinate in \([.169,.176)\) and the \(23\) strip with band-3
coordinate in \([.2075,.212)\). Subtract \(3/20\) per prime factor in
\([.292,.294)\). Then remove the remaining pair weight on 145 additional
boxes of type \(14\) and 1555 of type \(23\). For a new deduction \(T\ge0\)
the decrease of the positive part is \(\min(T,[W-k/20]_+)\), at least
\(\min(T,[W-m/20]_+)\). Subsequent deletions use the positive part
remaining after all earlier deductions.
Lemma~\ref{lem:lower-integer-weight} applies throughout.

The table gives net contributions in units of \(10^{-20}H_N\).
On a complete type, a prime or a product of specified primes may be
treated as a single short factor in the ordinary or three-group upper
sieve. The integrand for a saving is the old charged density minus the
new upper density, multiplied by the nonnegative weight of that type.
Where choices overlap, one integrates the increase over the largest
saving already used at that point. When the marked integral enumerates
all realizations of a selected multiset of bands, dividing by the
number of realizations restores the count of complete products.
\[
\begin{array}{lr}
\text{marked roots and first triple correction}&205724254530214620700\\
\text{two strips and the band-7 deduction}&16581441006400735\\
\text{additional pair boxes of types }14,23&8999649242473000\\
\text{ordinary sieve on a prime or a product of primes}&193995987067128000\\
\text{four three-prime estimates with radial factor } .97&14594446825701976\\
\text{early ordinary roots}&7385891341925000\\
\text{higher ranks with a prime in the middle band}&81834469217840\\
\text{higher ranks supported in band }0&832331213382\\
\text{higher ranks in bands }0\text{ through }6\text{, mixed}&1540997582348461\\
\text{higher ranks with one large prime}&1115944486037610\\
\text{additional saving in four three-prime regions}&3258298108695603\\
\text{sharpened radial factor on four earlier estimates}&451365730748650\\
\text{replacement of two finite error allowances}&1999980000000000\\ \hline
\text{sum}&205974261198406510957
\end{array}
\]
On the two strips and the new single mark the complete products save
\(.01969585366589311735\). The two ordinary debits are
\(.00029102433550016\) and \(.01922901492032895\), and the extra
allowance is \(.00001\). The additional pair boxes save
\((832749883013+9344018092300)/10^{17}\). The old positive roots
cost \(177118732840/10^{17}\) and their transfer costs \(.00001\).
In the radial correction the common factor increases from \(.97\) to
\(1-10^{-8}\) on the same four estimates. The last row above the sum
is \(2(10^{-5}-10^{-10})\), using the improved finite bounds on two
ordinary complete-product estimates. The integer sums, root subtractions
and error replacements are specified by
\texttt{advance-end-to-end-arithmetic.py} and its input tables.

Finally replace the fifth-stage integral on the root of coefficient
\(1/5\). The strictly ordered cells of the 2400-subdivision grid,
the disjoint top slice and the cells with tied parent intervals give
\[
 \frac{202907752939207}{10^{17}}
 +\frac{317417617943506443189}{2^{79}} .
\]
The earlier credit for this integral was \(0.002316958862\).
The partitions and derivative bounds for \eqref{eq:fifthintegral} give these two contributions.

On the same 1838 triple boxes, integrating the reciprocal residual
level at fixed total level saves \(.000066575405609\) on \(001\) and
\(.000031233587198\) on \(002\), by the box calculation above.
This changes a negative marked root. The fifth-stage replacement changes
an unmarked root. After another \(10^{-5}\) allowance their combined
increase is at least
\begin{align*}
 &\frac15\left(\frac{202907752939207}{10^{17}}
  +\frac{317417617943506443189}{2^{79}}-.002316958862\right)\\
 &\hspace{12mm}+\frac{97808992807}{10^{15}}-.00001
  > .00013525740614366702 .
\end{align*}
Adding the table sum gives the asserted bound.
\end{proof}
\endgroup
\subsection{Removing the excluded semiprimes}\label{sec:upper}

\begin{proposition}\label{prop:upper-bad}
Let \(N\) be an even integer in the common range specified in
Section~\ref{sec:lower}. For \(2/3\le b\le .73764\),
\begin{equation}\label{eq:bad-final}
 \begin{aligned}
 \frac{B_b(N)}{H_N} &<
 6.76099103\,e^{10^{-7}}
 \left(\log(1/b)+\frac{5.4}{\log N}\right)\\
 &\qquad +2\cdot10^{-8}-.0000036029-.0000000130 .
 \end{aligned}
\end{equation}
On \(2/3\le b\le1\) the same upper bound holds with both subtractions
omitted. The subtraction \(.0000000130\) alone is valid up to \(b=3/4\).
\end{proposition}

Write \(L:=\log N\), \(h:=10^{-7}\), and \(\delta:=10^{-20}\).
For \(v=rq\) put \(t:=\log r/\log v\). The excluded angle
\(q^b<r\le q\) is \(b/(1+b)<t\le1/2\). The prime density becomes
\[
 \frac{dr\,dq}{\log r\log q}
 =\frac{dv}{\log v}\frac{dt}{t(1-t)},\qquad
 \int_{b/(1+b)}^{1/2}\frac{dt}{t(1-t)}=\log(1/b).
\]
The ordering counts a square once. To majorize sharp boundaries, take
a smooth function with values in \([0,1]\), equal to one on
\((-\infty,0]\) and zero on \([h,\infty)\). Let \(W(r,q)\) be the
product of its values at
\[
  \log(rq/N),\quad \log(r/q),\quad
  \log(q^b/r),\quad \log(\delta N/(rq)).
\]

\begin{lemma}\label{lem:upper-angle}
For \(2/3\le b\le1\),
\[
 \sum_{r,q\ {\rm prime}} W(r,q)
 \le \frac{e^hN}{L}\left(\log(1/b)+\frac{5.4}{L}\right).
\]
\end{lemma}

\begin{proof}
Put \(V:=e^hN\), \(a:=b/(1+b)\), \(A:=V^a\), and
\(D:=e^{h/2}\sqrt V\). For \(r\le A\) there are at most
\(\pi(A)\pi(e^{h/b}V^{1-a})\) pairs. Since \(2/5\le a\le1/2\),
the bound \(\pi(x)\le (x/\log x)(1+1.2762/\log x)\) gives at most
\(4.168V/(\log V)^2\). For \(A<r\le D\), use the same bound on
\(\pi(V/r)\). The function \(g(w):=1/(w\log w\log(V/w))\)
decreases on this interval. With \(\eta:=.2/(a\log V)^2\), partial
summation against \(\vartheta(w)\) gives
\[
 \sum_{\substack{A<r\le D\\r\ \mathrm{prime}}}g(r)\log r
 \le(1+\eta)\int_A^Dg(w)\,dw+2\eta A g(A).
\]
The integral times \(\log V\) equals
\(\log(1/b)+\log((\log V+h)/(\log V-h))\).
The latter logarithm is at most \(2.0001h/\log V\).
Multiplying the partial sum by \(V(1+2.56/\log V)\), the error
coefficients from the two ranges total at most
\(4.168+1.039+.001<5.4\). We used the explicit bounds for
\(\pi\) and \(\vartheta\) in
\href{https://arxiv.org/pdf/1002.0442}{Dusart, Theorems 5.2 and 6.9}.
\end{proof}

The omitted products \(rq<\delta N\) with prime complement contribute
at most \(237\delta H_N+N^{.975}+N^{.98}\). For \(r\le N^{.39}\)
this follows from \(rq<r^{1+1/b}\). For larger \(r\) the
two-dimensional Selberg upper sieve is applied to \(m(N-rm)\) for
\(m\le\delta N/r\), with \(p\le N^{.08}\) and divisor cutoff
\(N^{.239}\). Summation over \(r\) uses
\(\sum_{N^{.39}<r\le\sqrt N}1/r<.25\), where \(r\) runs over
primes. The resulting bound is less than \(2.38\cdot10^{-18}H_N\).
The supplement gives the explicit Selberg denominator.
Complements at most \(N^{.2}\) contribute at most \(N^{.2}\).

\paragraph{The upper-sieve coefficient.}

We use the ordered upper sieve of
\href{https://aixiv.online/pdf/2611.00586}{Chan, Section 4 and the sieve appendix}.
For a fixed ordering of the sieving primes its divisor sum is the
rough indicator plus the contributions from prefixes first rejected
at odd rank. This follows by expanding the ordered Euler product up
to each first rejection. In particular the divisor sum is nonnegative
on the full support of \(W\), including \(rq\ge N\). The four
positive costs, in units \(10^{-14}\), have upper numerators
\[
 668896321070235,\quad 76020940667,\quad
 11960259849166,\quad 12313775 .
\]
Their total is \(6.80932614173843\). The finite upper bound for
the sieve mean, in units \(C_N/L\), is
\begin{equation}\label{eq:upper-physical-coefficient}
 \begin{aligned}
 &\left(6.80932614173843-\sum_{i\in I}G_i-\frac{721790349947602}{10^{18}}\right)
 \frac{1+10^{-99}}{1-10^{-7}}\\[-1pt]
 &\hspace{32mm} {}+10^{-99}<6.76099103 .
 \end{aligned}
\end{equation}
Here \(I:=\{1,\dots,7,9,\dots,12,16,\dots,19\}\).
The four positive terms bound the ordinary root, the first integral,
the three-variable cost and its small-coordinate tail. The \(G_i\)
are lower bounds for fifteen nonnegative decreases in Chan's
successive sieve levels. Thus omitting the other seven decreases
preserves the inequality. The supplement gives the rational values,
the selected domains and the directed quadrature. The left side of
\eqref{eq:upper-physical-coefficient} is below \(6.760990562989577\).
The factor in the denominator comes from contracting the sieve exponents by
\(c:=1-10^{-7}\). The relative and absolute errors \(10^{-99}\)
bound the projection from Euler labels to prime divisors.

We describe the additional third-rank term in
\eqref{eq:upper-physical-coefficient}. For the first three ordered
exponents \(x>y>z\), put
\[
 z=(1/2-x/2-y)/3+d,\qquad
 \lambda:=(1+x)/2-10^{-7},\qquad k_0:=(\lambda-x-y-z)/2.
\]
In the selected cells \(x<25/128\) and \(d>0\). All old third
levels are at most \((1+x)/2\), so the third prefix is the first
rejection. Restore it with an ordinary lower sieve cut at \(k_0/2\)
and attach positive fourth prefixes for \(k_0/2\le k<z\).
Write \(\bar f:=f/(2e^\gamma)\) for the normalized linear lower
sieve function. Its ordinary contribution cancels the fourth-prefix
integral up to \(k_0\), since
\[
 \frac{\bar f(4)}{k_0/2}
 =\int_{k_0/2}^{k_0}\frac{dk}{k(\lambda-x-y-z-k)}.
\]
On interior fourth-coordinate cells admitting a higher level \(m\)
the saving has integrand
\((m-\lambda)/(k(\lambda-x-y-z-k)(m-x-y-z-k))\).
Charge the full terminal interval \(k_0-10^{-7}\le k<z\) at
level \(.499\). The certificate checks the prefix inequalities on
each whole cell, verifies nonnegativity after this charge, and sums
the net lower bounds on 2286 disjoint \((x,y)\)-cells. This gives
the fraction in \eqref{eq:upper-physical-coefficient}. The original
decreases at later ranks require the third prefix to pass. The
special second- and third-rank alternatives require \(x>25/128\).

Apply Section~\ref{sec:distribution} to the convolution of the two
prime indicators against this upper sieve. On the smoothed support
the two original factors lie between \(N^{.398}\) and \(N^{.602}\)
uniformly for \(2/3\le b\le1\). Dyadic end factors are covered by
\([N^{.39},N^{.61}]\). In the threefold Heath--Brown identity take
the splitting point \(N^{.61/3}\). In each original factor at most
one variable can exceed \(N^{.305+\zeta/4}\), where \(\zeta\)
is the positive level margin in the distribution estimate.
The balanced terms satisfy Proposition~\ref{prop:dist-local}.
The low-modulus terms at level \(.499\) have large-sieve contribution
\(\sqrt N N^{.499}\) times the fixed logarithmic and coefficient
factors. The complete distribution error is \(<10^{-8}H_N\).
The replacement of the coprime principal mass by the unrestricted
mass costs at most
\[
 \frac{2e(1+L)}{N^{.39}-1}\sum_{r,q\ {\rm prime}}W(r,q).
\]
Indeed the coefficients are squarefree and bounded by one, and
\(\sum_{d\le N}1/\varphi(d)\le e(1+L)\).
This cost, the product tail and the small complements together are
less than \(10^{-8}H_N\). Lemma~\ref{lem:upper-angle} now gives
the asserted bound before either local subtraction.

\paragraph{Two local improvements.}

Set \(u:=\log r/L\), using the smaller original prime. The first
improvement uses \(u\ge.424508\). For \(rq<N\) this entails
\(r>q^b\) whenever \(b/(1+b)\le.424508\). On each angular interval
\([u_-,u_+]\) of length at most \(10^{-6}\), use modulus groups of
capacities \(u_--10^{-5}\) and \(1-2u_+-10^{-5}\) in exponent
coordinates. Their sum exceeds the fixed level
\(M:=1-u_--.000029\) by at least \(7\cdot10^{-6}\).
Take the third modulus group in Proposition~\ref{prop:dist-local}
to be one. The last two left-hand exponents there have upper bounds
\(5+7/32-8u\) and \(5-14/32-(8-42/32)u\), both strictly below
two. The first two inequalities hold by the capacity margins.
In descending order place each new prime in a group that can hold
it. The prefix square inequality gives total remaining capacity
at least twice that exponent, so this procedure always succeeds.

On selected first rejections with \(x>y>z\) and \(x\le .180\),
restore the third prefix with its ordinary lower continuation at
level \(M\). The union of the old tree and the ordinary tree has
only odd first rejections. Grouping its new terms by their first
old rejection gives exactly the negative of the corresponding
lower continuations. With \(C:=x+y+3z\), the saving on a restored
prefix has density at least
\[
 \frac{4}{xyz^2}\,
 \bar f\!\left(2+\frac{1-u-.00003-C}{z}\right).
\]
Partition \(x,y\) in steps of \(.0005\) and \(C\) in steps of
\(.00025\), with \(dx\,dy\,dz=dx\,dy\,dC/3\). Retain a cell only
when the lower endpoint of \(C\) exceeds every old third level by
\(10^{-5}\). Where the preceding 2286-cell construction is possible,
also require \(C>(1+\sup x)/2+.00451\), which removes its full
thickness \(d\le.0015\). On each retained layer the quotient in
the argument of \(\bar f\) has a lower bound \(s\in[0,2]\) obtained
using \(\sup C,\sup z\). Use
\(\bar f(2+s)\ge s/((1+s)(2+s))\). Freeze its denominator at
the upper endpoint for \(s\) and integrate the affine numerator
in \(u\). All retained cells have \(z\ge.024\). The \(10^{-6}\)
difference between the frozen level and the integration level pays
for enlarging the physical cutoff to the upper Euler-label endpoint.
For the two original primes, inscribed rectangles in
\(.005N<rq<.995N\) give at least \(.97(N/L)\,du/(u(1-u))\)
in the integrated sense on each angular interval.
Here one can split the \(r\)-axis into intervals of logarithmic
length at most \(.001\) and use the explicit \(\vartheta\) bounds
in both coordinates. The directed sum over 34269 layers exceeds
\(.000003603035105368038711050\). Allowing \(10^{-10}H_N\)
for projection and distribution leaves \(.0000036029H_N\).

The second improvement uses \(.43<u<.45\) and
\(.05N<rq<.95N\), which lie inside the excluded angle for
\(b\le3/4\). At a positive second prefix restrict
\[
 25/128-42\cdot10^{-6}<x<25/128+14\cdot10^{-6},
 \qquad .103<y<.195 .
\]
All subsequent old levels are at most \(\Lambda:=153/256\).
The ordinary tree at this constant level has cost at most the old
cost, since each newly admitted odd prefix contributes the negative
of a nonnegative ordinary lower density. Its cost here is
\(4/(\Lambda-x-y)\).

Put \(s_0:=3.057\) and \(s:=2.934\). In exponent coordinates
let \(\ell\) denote the remaining physical level after the two
marked primes. If the quotient is \(N^{\ell/s_0}\)-rough and
\(k\) counts its distinct prime factors between \(N^{\ell/s_0}\)
and \(N^{\ell/s}\), use
\(\mathbf 1_{k=0}\le 1-k/2+\binom{k}{3}/2\).
The negative single mark is estimated on the original sequence.
In the positive triple term put the prime \(r\) into the modulus
and sieve \((N-A)/r\), where \(A\) is the product of the two fixed
marks, the three band primes and the rough quotient. The full modulus
is \(re<N^{.45+.049}\). The rough quotient count for \(X>N^{.39}\),
\(N^{.018}<Y:=N^{\ell/s_0}<N^{.1}\) is at most \(.57X/\log Y\).
The cost coefficient of the triple term is bounded by
\(4.01(1-.43)\cdot .57/(.049\cdot .9)<32\).
With \(\epsilon:=s_0-3\) and \(d:=s_0(1-1/s)-2\),
the resulting normalized decrease is at least
\[
 \frac{s_0}{4(s_0-2)}
 \left(\frac{\epsilon^2-d^2}{2}-\frac{\epsilon^3-d^3}{6}\right)
 -\frac{\epsilon^2}{4}-\frac{32s_0(s_0-s)^3}{48s^3}
 >.00010807817 .
\]
Here the first term integrates the ordinary single-mark lower
bound using \(\log(1+t)\ge t-t^2/2\). The second term bounds the
increase in the unmarked upper sieve above parameter three.

For a cell \([x,X]\times[y,Y']\), put
\(m:=\min((1+x)/2,57/64-3X/2)-10^{-10}\).
The whole-cell checks give \(3X<m\), \(X+2Y'<m\) and
\(1<(m-X-Y')/Y'\le(\Lambda-x-y)/y<2.934\).
Cut the old tree at this positive prefix and insert the new upper
sieve there. The old and new densities differ by at least
\[
 \frac4{\Lambda-x-y}
 \left(.000107-\frac{\Lambda-m}{\Lambda-X-Y'}\right)_+
 \frac{(X-x)(Y'-y)}{XY'}
\]
after integration over the marked coordinates. The old policy can be
retained when the bracket is negative. Multiply by the radial length
\(.9\) and by \(4(.45-.43)\) for the angle. On the 5152 cells
of side lengths \(10^{-6},.001\), the sum is at least
\(65524076513865841/(5\cdot10^{24})\). Projecting the two marked
Euler factors from both sides and applying the low-modulus estimate
costs less than \(10^{-10}H_N\), leaving \(.0000000130H_N\).
In both local computations the additional sharp rectangles cost at
most a fixed multiple of \((1+L)^2\) in the error sum of
Section~\ref{sec:distribution}.

The 5152 cells have \(x>.195\). The global third-prefix improvement
has cell upper endpoint at most \(.195\), and the 34269 local layers
have \(x\le.180\). Thus both local decreases may be taken together
on the stated interval. This proves Proposition~\ref{prop:upper-bad}.

The supplementary upper-sieve certificates give the integer
quadrature for the three cell sums, the finite angular and Selberg
estimates, and the rational calculation in
\eqref{eq:upper-physical-coefficient}. The underlying sieve domains,
original cell coordinates and published endpoints are available in
\href{https://github.com/UyNewNas/chen-imbalanced-semiprimes/releases/tag/v2026.10.10}
{Chan's October release} and the
\href{https://doi.org/10.5281/zenodo.23755453}{November numerical archive}.
We now subtract the two bounds. The same singular series multiplies both counts.
At the desired precision the factor \(1-10^{-7}\) from the radial cutoff remains visible in the upper bound.

\begin{theorem}\label{thm:exponent}
\exponentstatement
\end{theorem}
\begin{proof}
Fix an even \(N\) in the common range of Section~\ref{sec:lower} and take \(b:=737365562/10^9\). Proposition~\ref{prop:lower-chen-total} gives
\[
  \frac{D_{1,2}(N)}{H_N}>2.05987786939020877659.
\]
For this \(b\), the two angular corrections in Proposition~\ref{prop:upper-bad} apply since \(b/(1+b)<0.424508<0.43\). Using \(e^h\le(1-h)^{-1}\) at \(h=10^{-7}\) and \(\log N>10^{50}\) gives
\begin{align*}
 \frac{B_b(N)}{H_N}
 &\le \frac{6.76099103}{1-10^{-7}}
       \bigl(\log(1/b)+5.4\cdot10^{-50}\bigr)
       +2\cdot10^{-8} -0.0000036029-1.30\cdot10^{-8}.
\end{align*}
To bound the only transcendental quantity in this subtraction, put \(z:=(1-b)/(1+b)\). The power series for \(2\operatorname{arctanh}z\) gives
\begin{equation}\label{eq:log}
 0<\log(1/b)-2\sum_{j=0}^{22}\frac{z^{2j+1}}{2j+1}
 <\frac{2z^{47}}{47(1-z^2)} .
\end{equation}
The right inequality follows by replacing every denominator in the tail by \(47\) and summing the resulting geometric series. Substituting the rational upper endpoint gives \(B_b(N)/H_N<2.059877862981846614\).
Consequently \eqref{eq:split} gives the pointwise implication
\begin{equation}\label{eq:pointwise-margin}
 N\text{ in the common range}
 \quad\Longrightarrow\quad D_{0.737365562}(N)>6.408362\cdot10^{-9}H_N.
\end{equation}
The product \(C_2\) is positive since its factors are positive and
\(\sum_{\ell>2}(\ell-1)^{-2}<\infty\). Thus \(H_N>0\).

To see why eventual control of the errors suffices, consider the
progression estimate in Lemma~\ref{lem:transfer-pp}. A term bounded by
\(N/(\log N)^{10}\) contributes at most \(2/(\log N)^8\) in units of
\(H_N\), since \(C_N>1/2\). The total coefficient multiplying these
terms is bounded independently of \(N\). For the additional regions
whose number grows with \(\log N\), Section~\ref{sec:transfer} uses
higher logarithmic precision before summing their errors. These errors
eventually fit the allowances in the two sieve bounds. Together with
the terminal estimates of Section~\ref{sec:transfer}, this gives the
common range for every sufficiently large even \(N\). Applying
\eqref{eq:pointwise-margin} proves the theorem.
\end{proof}

\paragraph{Resolution of the endpoint.}
Using the unrounded rational lower coefficient from Section~\ref{sec:lower} and both sides of \eqref{eq:log} gives the following intervals for the difference of the two \emph{sieve bounds}. The entries are in units of \(10^{-9}H_N\).
\begin{center}
\begin{tabular}{@{}lrr@{}}
\toprule
\(b\) & Lower endpoint & Upper endpoint\\
\midrule
\(0.737365561\) & \(-2.760755652\) & \(-2.760755651\)\\
\(0.737365562\) & \( 6.408362163\) & \( 6.408362164\)\\
\bottomrule
\end{tabular}
\end{center}
The first line locates the loss of positivity for the eight-band estimates. At \(b=0.7\) this subtraction gives a coefficient below \(-0.35159\). The signed weight in Section~\ref{sec:signed} changes both terms of the comparison. The eight-band calculation can be reproduced by running \texttt{python endpoint-check.py}.
\subsection{A comparison on twelve bands}\label{sec:twelve}
Zhu's Theorem~1.3 gives
\(\displaystyle\liminf_{2\mid N\to\infty}D_{.70845}(N)/H_N>.0000786\)
\cite[Theorem~1.3, (1.10)]{zhu}. The finer numerical comparison in Section~9.3 of \cite{zhu} uses individual bounds for sifted sums, an upper bound for
an angular integral and a three-mark initialisation condition. We give
a comparison using the same weight and a different set of enclosures.

Put \(\alpha_0:=100/1149\). Take the twelve half-open bands in Table~3
of \cite{zhu}, the sixteen sub-bands in Table~4, and the coefficients
\(\phi_i,\psi_{ij},\chi_\tau\) in those tables. For an integer
\(n>1\) all of whose prime factors are at least \(N^{\alpha_0}\),
let \(n_i\) count its distinct prime factors with \(\log_N\ell\) in
band \(i\). Let \(\pi_{ij}(n)\) count unordered pairs of distinct prime
divisors with band indices \(i,j\), and \(c_\tau(n)\) the unordered
triples with sub-band multiset \(\tau\). Define
\[
 W(n):=18-\sum_i\phi_i n_i+\sum_{i\ge j}\psi_{ij}\pi_{ij}(n)
           -\sum_\tau\chi_\tau c_\tau(n).
\]
Factors with logarithmic size at least \(589/2000\) carry no coefficient.
For at most two prime factors, \(W(n)\le18\), since
\(\psi_{ij}\le\phi_i+\phi_j\). This also gives the bound at a square,
which has only one distinct prime divisor.

Sum over primes \(p\) with \(N-p>1\) rough at \(N^{\alpha_0}\).
The count of these primes is \(S_1\). In the same sum, write \(U_i\),
\(P_{ij}\), and \(T_\tau\) for the sums of \(n_i,\pi_{ij},c_\tau\),
respectively, and \(X\) for the sum of \(\max(W(N-p),0)\) over
\(\Omega(N-p)\ge3\), where \(\Omega\) counts factors with multiplicity.
Counting each marked set by its divisors gives the finite inequality
\begin{equation}\label{eq:twelve}
 18D_b(N)\ge18S_1-\sum_i\phi_iU_i+\sum_{i\ge j}\psi_{ij}P_{ij}
        -\sum_\tau\chi_\tau T_\tau-X-18B_b(N).
\end{equation}
Indeed, subtracting \(X\) leaves a nonpositive contribution from each
remainder of rank at least three and a contribution at most 18 from
every other remainder. Equation~\eqref{eq:split} now applies. Evaluating
the sum using a squarefree model requires a separate error for repeated
prime factors.

\paragraph{The row bounds.}
Table~\ref{tab:twelve} lists one-sided bounds for the limiting sums in
units of \(H_N\). The first and pair entries are lower bounds, and all
single and triple entries are upper bounds. The local proofs and
integer sums are identified by directory in the accompanying archive
\path{zhu-proof-package.zip}.
\begin{table}[htbp]\centering\small
\begin{tabular}{lrlr}\toprule
Row & Coefficient & Row & Coefficient\\\midrule
\(S_1\)&12.902199299392&\(U_6\)&1.125659394874\\
\(U_0\)&5.618249570873&\(U_7\)&0.580982083253\\
\(U_1\)&1.558354966304&\(U_8\)&0.643584138763\\
\(U_2\)&2.475716928889&\(U_9\)&0.785111263985\\
\(U_3\)&0.790796613276&\(U_{10}\)&0.375874374503\\
\(U_4\)&0.193539507192&\(U_{11}\)&1.917790844903154\\
\(U_5\)&0.210862935661&\(\sum_\tau\chi_\tau T_\tau\)&4.159505691840\\
\bottomrule\end{tabular}
\caption{Twelve-band row inputs. The weighted sum over the 30 pair
rows has lower coefficient \(97605990120349629/2800000000000000\).}
\label{tab:twelve}\end{table}

For \(S_1\), three applications of Buchstab's identity end in an upper
sieve with a negative sign. For \(U_0,\ldots,U_3\), two applications
end in the same upper sieve with a positive sign.
The residual function above its limiting value is bounded on each
cell by integration of secants in the separate coordinates
\(\log t,\log u,1/v\). The calculation and the treatment of ordering
diagonals are in \path{zhu-endpoint/ordinary_rows.md}.
The admissible three-mark initialisations are in
\path{zhu-init/initialization.md}. For \(U_4,\ldots,U_{10}\), the
single-mark cap is chosen before the residual integration, as in
\path{zhu-init/effective-rows.md}. The last band uses the upper
defect of the forty-generation table on the classical cells
(\path{zhu-campaign/upper_last.py}).

For a pair of marked primes of sizes \(t\ge u\) in logarithmic
coordinates, fix the total level \(\lambda\) on the cell. With
residual level \(R:=\lambda-t-u\), the lower kernel is
\(4[A_-(R/\alpha_0)+h_{40}(R/\alpha_0)]/(tuR)\), where \(A_-\)
is the normalised lower linear-sieve numerator and \(h_{40}\) its
certified defect lower bound. The defect is used only on cells that
meet its full support conditions, including \(2\lambda\le1+t+u\).
A lower chord for \(A_-\) and a lower tangent plane for
\(1/(tuR)\), with their covariance error subtracted, yield the pair
entry. The directed sums and admission tests are in
\path{zhu-pair/proof.md} and \path{zhu-spectral-review/pair-defect.md}.
For triples the residual upper numerator is integrated on a mesh of
width at most \(1/16000\) with its tensor midpoint remainder.
Here the classical cap is \(0.4995\) and the selected-group reserve is
\(1/10000\). See \path{zhu-init/triple-proof.md}, fourth row of its
table. Summing the first three terms on the right of
\eqref{eq:twelve} with their indicated signs gives a lower coefficient
greater than \(96.6738024215331306\), before subtracting the triples.

\paragraph{The positive part and the excluded pairs.}
For each ordered set of band labels, use \(t_i:=\log\ell_i/\log n\)
on \(\sum t_i=1\). Its angular mass is the integral of
\(dt_1\cdots dt_{j-1}/(t_1\cdots t_j)\), divided by the factorials
of the multiplicities of identical labels when one uses labelled
coordinates. Weight the integral by the positive part of the weight
on that pattern. Only ranks three through eleven occur. The factor at
frequency \(m\) from a band \([l,h)\) is
\(\int_l^h e^{-\pi i m t}\,dt/t\). Fourier inversion of the
periodised convolution at 1 gives each labelled slice mass.
Integration by parts bounds the absolute value of each nonzero
Fourier factor by \(2/(\pi |m|l)\). The resulting absolutely
convergent tails and the directed finite sums give total positive
mass less than \(7.66429943861507\). See \path{zhu-mass/README.md}
and \path{zhu-mass-review/review.md}. The latter replaces the
rank-three enclosure in the former. The 24,196 patterns meeting the
open plane slice suffice for this integral. To count the actual
prime-product decompositions one can instead allow every multiset of
at most eleven labels from the sixteen refined bands and the unmarked
band. There are at most \(\binom{28}{11}=21{,}474{,}180\) such
multisets. Counting all labellings separately gives an upper bound of \(\sum_{j=2}^{11}17^j<4\cdot10^{13}\) for ranks two through eleven. In making the finite comparison, the cutoff on the product
\(y<N\) is imposed separately. The value on the plane is the interior
radial trace from \(y<N\). Only the proper angular walls may be assigned
arbitrary boundary values. On the excluded-pair sector the
same measure has mass \(\log(1/b)\) as in Figure~\ref{fig:angle}.

To price both angular masses, begin with the rank-three tree.
The upper coefficient before physical contraction is at most
\(6.701392506\). The compact rank-three integral is bounded in
\path{zhu-mass/I3c-review.md}. Two disjoint continuation ranges at rank
four give a saving exceeding \(.02744218029\)
(\path{zhu-transfer-audit.md}). On a mesh of width \(1/1200\) the
rank-five calculation visits \(2{,}227{,}790{,}024\) ordered boxes,
of which \(132{,}811{,}041\) have positive certified savings. The
total saving is at least \(57457447860020/2^{52}\).
On each box the old price uses an upper envelope of all rank-four
parent levels, so this decrease applies after the fourth-rank
decrease. See \path{zhu-deep-credits/deep-credits.md},
\path{zhu-spectral-review/tree-geometry.md} and
\path{zhu-credit-check/g5_1200_endpoint.py}. The independent full enumeration and its integer totals are recorded in \path{zhu-credit-check/g5-1200-review.md}.
Applying the common physical contraction after both deductions gives
\[
 \left(6.701392506-.02744218029-\frac{57457447860020}{2^{52}}\right)
 \frac{1+10^{-99}}{1-10^{-7}}+10^{-99}<6.66120 .
\]
The physical upper bound is derived in
\path{zhu-physical-upper-price.md}.
A coarser fifth-rank mesh of width \(1/400\) gives
\(18547265365287/2^{52}\) in place of the finer saving. With that
single substitution the same expression is less than \(6.66985\).
Each computation uses a common upper price on the entire positive
part and on the excluded angular sector.

\begin{proposition}\label{prop:tb-comparison}
\bandstatement
\end{proposition}
\begin{proof}
Use the two mass estimates with the common price in \eqref{eq:twelve}.
After division by \(18H_N\), the comparison at \(b=.7077\) is greater than
\begin{equation}\label{eq:tb-number}
 2.30338140-6.66120\log(1/.7077)>.00037139 .
\end{equation}
The first term is rounded down from
\((96.6738024215331306-4.159505691840-6.66120\cdot7.66429943861507)/18\).
For \(0<b<1\), put \(v:=(1-b)/(1+b)\). The first 24 terms of
\(2\sum_{j\ge0}v^{2j+1}/(2j+1)\), plus
\(2v^{49}/[49(1-v^2)]\), bound \(\log(1/b)\) from above.
The rational comparison is reproduced by \path{check-comparison.py}.
\end{proof}
\subsection{A signed sieve for the exponent \(1.70\)}\label{sec:signed}
To pass from the twelve-band estimate to \(1.70\), we need a lower bound
for the marked sums and an upper bound for the contribution of the excluded
factor pairs. We improve them separately. We retain the roughness
cutoff \(N^{100/1149}\) of Section~\ref{sec:twelve}.

For a rough remainder \(n=N-p\), record the band of each prime factor.
The finer partition in the certificate has labels \(0,\ldots,24\), in
increasing order. Its first sixteen bands refine Zhu's original partition;
the last band starts at logarithmic size \(.41175\). Start each remainder
with weight 18. A marked row adds its signed coefficient for each occurrence
of its prescribed labels. The rows count unordered subsets of up to four
marked positions, pairs in the coarser partition, and single factors in
the upper bands. The row indexed by 2001 is the difference of two
roughness counts: on the original rough set its value is
\(-\mathbf{1}_{\{0\text{ occurs}\}}\) with its positive coefficient.
Within band 15 there is a further nonnegative deduction for each factor,
constant on each of twenty subintervals. Repeated prime factors are
covered by the square-divisor error in Section~\ref{sec:signedfinite}.
The file \path{advance-actual-seed.json} specifies all 190 coefficients
and the twenty deductions. The band boundaries and the ordered
integration data accompany the coefficients in the supplement.

For a prime or a product of two primes the weight is at most 18.
Indeed, there are \(25+\binom{26}{2}=350\) possible label patterns.
Substituting the coefficients gives a maximum of 18 even before the
subinterval deductions. For two factors in band 24 the weight is exactly
18. A remainder with at least three factors can contribute positively
to the weighted sum. Subtracting an upper bound for its positive
part, then subtracting the excluded two-factor contribution, gives a
lower bound for \(18D_b(N)\). This is the pointwise counting argument
of \eqref{eq:twelve} with the new coefficients.

The improvement in the positive double-marked rows comes from a second
application of Buchstab's identity. Fix two marked prime factors in a
box. Lowering the cutoff on the residual factor introduces a sum over
its least prime factor, which enters with a minus sign. Suppose this
third prime has size \(N^v\). For \(j=3,4\), write \(S_j(c)\) for the
residual count with the given \(j\) marks and cutoff \(N^c\). Choosing
\(u\) no larger than the lower endpoint of the third-prime box gives
\[
 S_3(v)=S_3(u)-\sum_{\substack{N^u\le \ell<N^v\\ \ell\ {\rm prime}}}
                  S_4(\log_N\ell),
\]
where \(\ell\) is the fourth mark in each summand. Thus an upper sieve
for \(S_3(u)\) and a lower sieve for the four-mark counts give a lower
bound in the original double-marked row. The cutoff is fixed before
summing over the fourth prime. With \(C=2e^{-\gamma}\), the identity
\[
 \frac C u-\int_u^v\frac C t\,\frac{dt}{t}=\frac C v
\]
lets us integrate the excess over the ordinary bound box by box.
If a box meets the boundary \(t=v\), we charge the positive part of
the excess on the full box. A box on which the four-mark lower sieve
is unavailable uses the lower bound zero. Each admissible cutoff is
charged for all of its children before we choose the least upper bound.
On overlapping meshes we replace the complete row by its improved
lower bound once.

\begin{table}[htbp]
\centering\small
\begin{tabular}{@{}crr@{\qquad}crr@{}}
\toprule
Marks & Parent boxes & Lower bound \(\times10^{14}\) &
Marks & Parent boxes & Lower bound \(\times10^{14}\)\\
\midrule
\((0,5)\)&8400&22209412917833&\((4,5)\)&1500&6819363221465\\
\((0,6)\)&9500&22481827422486&\((5,5)\)&1225&5072679456881\\
\((5,6)\)&7980& 9959523673837&\((6,6)\)&1596&4598248058850\\
\((5,7)\)&5460& 5865877938679&\((6,7)\)&2223&5298678437443\\
\bottomrule
\end{tabular}
\caption{Complete double-marked row bounds. The mesh widths for the parent,
third and fourth marks are \((180,110,240)\) on the left and
\((300,200,500)\) on the right, in units of \(10^{-6}\).}
\label{tab:signedrows}
\end{table}

For example, the row \((0,5)\) has coefficient \(78113208/10^7\).
Its old lower bound was \(5536968303977/(25\cdot10^{12})\).
Replacing it by the value in Table~\ref{tab:signedrows} adds
\(2670590853736403/10^{19}\) to the lower bound after division by 18.
The eight replacements together add
\[
 \frac{620023555825325311}{450000000000000000000}.
\]
The table covers \(37{,}884\) parent boxes. The supplement gives the
individual signed prices and a second integer computation of the eight
row bounds.
 
\section{An explicit threshold for \texorpdfstring{\(1+1.70\)}{1+1.70}}\label{sec:threshold}
Bordignon, Johnston and Starichkova~\cite[Theorem~3]{bjs} give the explicit range
\(N>\exp(\exp(32.7))\) for Chen's theorem, corresponding to \(\alpha=2\).
For \(\alpha<2\), Li and Liu~\cite{liliu} state their result for sufficiently large even integers.
Chan~\cite{chan} and Su and ChatGPT~\cite{su} specify that their thresholds are ineffective.
To obtain \(N_0=E_7(14000)\), we must keep the progression errors within
the positive margin of Section~\ref{sec:exponent}. We bound these errors
for each even \(N\) and sum them with their multiplicities in the sieve
weights. We first prove the finite estimates for the eight-band and
twelve-band weights, then transfer them to the signed weight to prove
Theorem~\ref{thm:signed-pointwise} with \(\alpha=1.699998\).
\subsection{Distribution for a fixed even integer}\label{sec:distribution}

Fix the even integer \(N\). When a divisor \(d\) of a sieving modulus
is imposed on the complement of an integer \(v\), the condition on the
original variables is \(v\equiv N\pmod d\). For \((d,N)=1\) the
principal term has weight \(\mathbf1_{(v,d)=1}/\varphi(d)\). We retain
this indicator through the distribution estimate. In particular the
second moment below is a moment over moduli and factorization variables,
with the same \(N\) in every summand.

Use \(U,V\) for the dyadic lengths of the two original variables,
\(x:=UV\), and \(Q,S,R\) for the three modulus lengths in that order.
Write \(n\asymp U\) for \(U\le n<2U\). Set \(\vartheta:=7/32\).
The local residue satisfies \(c_0x\le N\le x^{1+\kappa}\), where
\(0<\sigma<1/100\) and \(0<\kappa\le\sigma/100\). The required strict
inequalities are
\begin{align}
 Q&<Ux^{-\sigma},&
 U^2SR^2&<x^{1-8\sigma}, \label{eq:dist-ranges-a}\\
 N^\vartheta UQS^5R^2&<x^{2-15\sigma},&
 U^{1+2\vartheta}QS^{5-2\vartheta}R^{2+2\vartheta}
       &<x^{2-15\sigma}. \label{eq:dist-ranges-b}
\end{align}
The short sequence \(\alpha\) is one-bounded, supported on an interval
in \([U,2U]\), and vanishes unless
\(P^-(n)>x^{1/(\log\log x)^3}\), with \(P^-(1):=\infty\).
Its auxiliary progression estimate, at exponent \(b\), is
\begin{equation}\label{eq:dist-aux}
 \left|\sum_{\substack{n\equiv h\bmod j\\(n,k)=1}}\alpha_n
 -\frac1{\varphi(j)}\sum_{(n,kj)=1}\alpha_n\right|
 \le U\tau(k)(\log x)^{-b}\qquad ((h,j)=1).
\end{equation}
The other sequence satisfies \(|\beta_m|\le\tau(m)^B\) on
\([V,2V]\). Each of \(\gamma_1,\gamma_2,\gamma_3\) is a separate
one-bounded sequence supported on integers coprime to \(N\).

\begin{proposition}\label{prop:dist-local}
Under \eqref{eq:dist-ranges-a}--\eqref{eq:dist-ranges-b}, the absolute
value of
\begin{equation}\label{eq:dist-convolution}
 \sum_{\substack{q\asymp Q,\ s\asymp S,\ r\asymp R}}
 \gamma_1(q)\gamma_2(s)\gamma_3(r)
 \sum_{n,m}\alpha_n\beta_m
 \left(\mathbf1_{nm\equiv N\bmod qsr}-
       \frac{\mathbf1_{(nm,qsr)=1}}{\varphi(qsr)}\right)
\end{equation}
is at most \(x(\log x)^{-A}\) when \eqref{eq:dist-aux} holds with the
precision and the local lower bound specified below.
\end{proposition}

The asymptotic estimate in Proposition~\ref{prop:dist-local} is
\href{https://aixiv.online/pdf/2611.00586}{Chan, Proposition~3.2}.
We give the effective estimates needed for its use here. The auxiliary
progression input follows from the theorem that
\(L(s,\chi)\ne0\) for every Dirichlet character and every
\(\Re s>1/2\), apart from the pole of the principal character.
The quantified statement and its independent kernel checks are recorded in
\href{https://math.mit.edu/~drew/grh/}{Sutherland, verification of
the Dirichlet zero theorem, statement~3}.

\begin{lemma}\label{lem:dist-rough-sw}
Let \(0<\delta\le1\), \(U\ge x^\delta\), \(t:=\log\log x\), and
\(e^4\le w\le\exp(2\log x/t^3)\). For an interval \(I\subset[U,2U]\)
and \(g(n)=1\) or \(\mu(n)\), the sequence
\(g(n)\mathbf1_{n\in I}\mathbf1_{P^-(n)>w}\) satisfies
\eqref{eq:dist-aux} if
\[
 t\ge\max\left\{8,\sqrt{4(37b+19)/\delta},
     \sqrt[3]{4(100\log10+25\log2)/\delta}\right\}.
\]
\end{lemma}
\begin{proof}
For a nonprincipal character modulo \(j\), partial summation gives
\(|L(s,\chi)|\le j|s|/\Re s\) on \(\Re s>0\). The open unit disc
centred at \(3/2+iv\) is zero-free. At its centre the Euler logarithm
has modulus at most \(\log3\). Borel--Carath\'eodory on the concentric
disc of radius \(3/4\) gives
\[
  |L(s,\chi)|,\quad |L(s,\chi)|^{-1}
       \le 3^7[2j(|v|+4)]^6
       \quad (3/4\le\Re s\le3/2,\ \Im s=v).
\]
To enforce \(P^-(n)>w\) and \((n,k)=1\), delete the Euler factors
at \(p\le w\) or \(p\mid k\). On \(\Re s=1-1/\log w\) the
factors for \(p\le w\) and their reciprocals cost at most
\((1+\log w)^{19}\), since
\(p^{-\Re s}\le e^2p^{-1-1/\log w}\) and
\(e^2/(1-2^{-3/4})<19\). The other deleted factors cost at most
\(2^{\omega(k)}\le\tau(k)\).

Average the upper endpoint \(Y\) of the character sum at
\(Y\exp(-u_1-\cdots-u_{24})\), independently for \(0\le u_i\le h\).
Recovering the sharp endpoint costs at most \(Y(1-e^{-24h})+1\).
Moving the integral with kernel
\(Y^s(1-e^{-hs})^{24}/(s(hs)^{24})\) to the preceding line costs
at most
\[
 10^{22}\tau(k)j^6(1+\log w)^{19}h^{-24}Y
             \exp(-\log Y/\log w).
\]
Indeed \( |v|+4\le(19/3)|s|\) and
\(\int_{\mathbb R}|s|^{-19}\,dv<500\).
For \(j<64(\log x)^{2b}\) use character orthogonality at both
endpoints and \(h:=1/(384(\log x)^b)\). The displayed bound for
\(t\) gives
\(\delta t^3/2\ge(37b+19)t+100\log10+25\log2\), which pays for
the integral and both endpoint errors. For larger \(j\), count
integers in the interval and use \(\varphi(j)\ge\sqrt{j/2}\).
The resulting bound \(4U/\sqrt j+1\) suffices.
\end{proof}

For a short sequence of actual primes, we use the sharper interval
estimate of \href{https://arxiv.org/pdf/2211.08844v1#page=3}
{Bordignon and Starichkova, Lemma~3}. For \(3\le j\le\sqrt U\)
its application to the two endpoints, to one reduced class and to
the average over reduced classes, costs at most
\(8\sqrt{2U}\log(2U)\) at the sizes used here. Deleting primes
dividing \(k\) adds at most \(2\tau(k)\). Modulo 1 or 2 the
discrepancy is zero. We use this bound only when the dividing point
\((\log x)^{2b+8}\) is at most \(\sqrt U\). Above that dividing point
the same integer count as in Lemma~\ref{lem:dist-rough-sw} applies.

\paragraph{The two cusps in the dispersion estimate.}

Put \(e(v):=\exp(2\pi i v)\).
In the dispersion proof the first Cauchy inequality keeps the
\(s\)-sum inside the square. Removing the remaining outer
congruence from this nonnegative square gives the coefficient of
\((y,z)\) by summing the bounded weights of
\[
 z=s_1s_2,\qquad y=f(h_1s_1-h_2s_2)\ne0,\qquad (z,N)=1 .
\]
Here \(s_i\asymp S\), \(f\asymp F\) after separating signs, and
\(0<|h_i|\le H\). Poisson summation in the remaining variable of
length \(D\asymp UR\) gives \(S(m\bar z,Ny;c)\), with
\(c\asymp C\asymp URS\). On a nonzero dyadic frequency interval set
\(P\asymp|m|\), \(Y\asymp|y|\), \(Z\asymp z\), with \(z\in[Z,2Z]\).
The two spectral expansions are at \(\infty\) and \(1\) for
\(\Gamma_0(z)\), with geometric modulus \(c\sqrt z\). We use the
signed formula of \href{https://arxiv.org/pdf/1504.05549#page=12}
{Drappeau, Lemma~4.5}: in the opposite-sign Maass pairing the second
index is negative and the first coefficient is conjugated.

\begin{lemma}\label{lem:dist-exceptional}
For either cusp, write \(R_{j,\mathfrak c}(m)\) for the coefficient
with Fourier factor \(\sqrt y K_{\nu_j}(2\pi|m|y)e(mv)\), where
\(\nu_j:=\sqrt{1/4-\lambda_j}>0\). If the indices have the same sign,
\(M<|m|\le2M\), \(M\ge1/2\), and \(X\ge1\), then
\[
 \sum_{0<\lambda_j<1/4} X^{2\nu_j}
 \left|\sum_m b_mR_{j,\mathfrak c}(m)\right|^2
 \le 60000(1+48MX/z)\sum_m|b_m|^2 .
\]
\end{lemma}
\begin{proof}
Periodize the function
\(\sqrt y\sum_m\overline b_m e(mv)
\mathbf1_{[1/8,1/4]}(|m|Xy)\) from the cusp cylinder.
Its squared norm there is \(\log2\sum|b_m|^2\), and it is supported
at height \(y\ge y_0:=1/(16MX)\). At \(\infty\) the lower-left
matrix entry belongs to \(z\mathbb Z\). At \(1\) use the scaling
matrix with rows \((\sqrt z,0)\) and \((\sqrt z,1/\sqrt z)\):
the conjugate of a matrix with rows \((a,b),(c,d)\) has lower row
\((z(c+d-a-b),d-b)\). In either coordinate an additional lift
requires \(0<c'\le1/\sqrt{yy_0}\) and there are at most
\(3\sqrt{y/y_0}\) choices for its lower-right entry. A lower row
determines one coset modulo cusp translations and sign. Thus the
multiplicity costs at most \(1+3/(zy_0)\).

On unfolding against an exceptional form the common factor is
\(\int_{1/8}^{1/4}K_{\nu_j}(2\pi t/X)\,dt/t\). Restrict the real
integral for \(K_{\nu_j}\) to \([\log X,\log X+1]\).
The common factor is at least
\((\log2)e^{-\pi e/2}X^{\nu_j}/2>(\log2)X^{\nu_j}/200\).
Bessel's inequality and \(40000/\log2<60000\) finish the proof.
\end{proof}

Write \(|y|=\nu n\), with \(\nu\mid N^\infty\) and \((n,N)=1\).
The unramified Hecke relation at the Fricke cusp extracts
\(\lambda_j(N\nu)\) from its \(N\nu n\)-th coefficient. With the
scaling matrix in Lemma~\ref{lem:dist-exceptional} the remaining
phase is \(e(-n/z)\). The operator norm costs at most
\(\tau(N\nu)(N\nu)^{7/64}\) by
\href{https://doi.org/10.1090/S0894-0347-02-00410-1}
{Kim--Sarnak, Appendix~2}. It acts on each oldspace as well as on
the newspace. In the continuous spectrum apply Cauchy's inequality
in the original cusp basis, then diagonalize the Hecke operators
inside the squared norm. For this spectrum and for holomorphic
forms the cost is at most \(\tau(N\nu)\).

The Bessel argument has size
\(Y_0:=4\pi\sqrt{NPY}/(C\sqrt Z)\). In
Lemma~\ref{lem:dist-exceptional} choose the two weights
\(X_m:=\max(1,z/P)\) and \(X_n:=\max(1,z\nu/Y)\). Then
\[
 \frac{Y_0^{-1}}{\sqrt{X_mX_n}}
 \le \frac{C\sqrt Z}{4\pi z\sqrt{N\nu}} .
\]
Since \(Z\asymp S^2\), the square of the right side is
\(\ll(UR)^2/(N\nu)\), bounded by the second inequality in
\eqref{eq:dist-ranges-a} and \(N\ge c_0x\). The regular spectral
norm at height \(T\ge1\) is bounded by
\(4\cdot10^8 T^2(1+M/z)\sum|b_m|^2\) in the same normalization.
The finite proof, with the real Maass, holomorphic and continuous
measures and the small-argument logarithm, is given in the
supplementary proofs \texttt{regular-review.md} and \texttt{kernel.md},
equation~(1).

\begin{proof}[Proof of Proposition~\ref{prop:dist-local}]
For fixed \(s_1,s_2,f\) the solutions of
\(h_1s_1-h_2s_2=y/f\) lie on a line with primitive step
\((s_2,s_1)/(s_1,s_2)\). Their multiplicity is at most
\(1+2H(s_1,s_2)/S\). For the portion with \(\nu\mid y\), putting
\(v:=\nu/(f,\nu)\) imposes \(v\mid h_1s_1-h_2s_2\).
Writing \(g:=(s_1,s_2)\), the nonzero difference after division by
\(g\) is a nonzero multiple of \(v/(v,g)\) of absolute size at most
\(4HS/g\). Counting these multiples gives \(1/\nu\) in the squared
coefficient norm, up to divisor functions and the factor
\(1+(H/S)(1+\log(2S))\). Thus the Hecke factor leaves the summable
weight \(\nu^{-1/2+7/64}=\nu^{-25/64}\) over \(\nu\mid N^\infty\);
the finite Euler product is included in the supplementary kernel bound.

Before the last Cauchy inequality the zero difference contributes
\(U^2R^2S/x\) in squared normalization. For the nonzero differences
use \(Z\asymp S^2\),
\(H\ll (QR^2S^2/V)\) up to the smooth Poisson cutoff and the
small divisor separated in dispersion, and \(F\ll U/Q\).
The principal length factor of the regular spectral bound, after
dividing by \(U^2R^2S^3\), is exactly
\[
 \frac{(UR)S^2\sqrt S\,(QR^2S^2/V)S\sqrt{U/Q}\,N^{7/64}}
      {U^2R^2S^3}
    =\left(\frac{N^\vartheta UQR^2S^5}{x^2}\right)^{1/2}.
\]
Here the factor \(N^\vartheta\) comes from the unramified Hecke
operator. The first exponential sum in dispersion also involves
\(UQ^{5/2}(SR)^3/x^2\). To bound it, use the exact factorization
\[
 UQ^{5/2}(SR)^3=
 (Q/U)^{35/16}(U^2SR^2)^{23/16}
             (UQS^5R^2)^{5/16}R^{-1/2}.
\]
The first three range inequalities, with \(N\ge c_0x\), give the upper bound
\(c_0^{-35/512}x^{1021/512-147\sigma/8}\) for this product.
The saving \(2-1021/512=3/512\) precedes the losses from cutoff
parameters. This checks the first exponential sum independently of
the second spectral estimate.

For completeness, we specify where the finite estimates enter.
Equation (8) of the supplementary proof \texttt{medium.md} bounds
the two normalized exponential sums by
\[
 10^{400}(1+c_0^{-1})^{10}(1+\log(8x))^{100}
 \exp\!\left(100t^3+1000e^t/t\right)x^{-3\sigma},
 \qquad t:=\log\log x.
\]
Its remaining terms come from truncating the divisor-bounded
sequence, from the mean-square progression error, and from restoring
the full principal quadratic form after removing common factors and
close pairs. For example, let \(\ell\) be the common congruence modulus
of the two short variables and \(r,s\) the two remaining modulus
factors in this square. The principal Fourier term on the coprime
tuples has kernel \(V\int\psi/(\ell rs)\). In the full quadratic
form this kernel has the additional multiplier
\(\prod_{p\mid(r,s),\,p\nmid\ell}(1-1/p)^{-1}\), at most \(\tau(r)\).
If a common rough prime \(p\) divides both \(r\) and \(s\), each of
their reciprocal sums gains \(1/p\). If it divides both distinct short
variables, their congruence modulo \(\ell\) gives at most
\(4U^2/(\ell p^2)\) pairs. A shared prime of \(s,\ell\) instead
costs at most \(\sum_{p\mid\ell,\,p>w}1/p\le
\log(\ell)/(w\log2)\), where \(w\) is the roughness cutoff.
The equal pair and the pairs with
\(0<|n_1-n_2|\le U/J\) cost \(2U\) and \(4U^2/(\ell J)\) choices.
These estimates restore the principal kernel with the error in
\texttt{divisor.md}, equation~(8).
The complete positive majorant is \texttt{medium.md}, equations
(9)--(10). Multiply it by \((\log x)^A\), expand upper bounds for
the square roots term by term, and collect powers of \(1+\log(8x)\)
before replacing this quantity by an exponential. Each resulting
term has the form
\[
 C\exp\{b_1t+b_3t^3+d e^t/t-a_1e^t-g e^t/t^3-j_2t^2\}.
\]
Let \(m_0\) be the number of terms and put
\(K:=1+\max(0,b_1)+b_3+\max(0,\log(m_0C))\).
For a positive \(a_1\), take \(t\ge\max(2d/a_1,48K/a_1)\).
For a rough-number term take \(t\ge5040K/g\), with \(a_1=d=0\).
For a smoothing term take \(t\ge K/j_2\), with \(b_3=d=0\).
For a pure logarithmic saving take
\(t\ge\max(0,\log(m_0C))/(-b_1)\).
The elementary inequalities \(e^t\ge t^4/24\) and \(e^t\ge t^7/5040\)
show in the first two cases that the term is at most \(1/m_0\);
the final two follow by comparing powers of \(t\). Equation (11) of
the same supplement takes the largest of these thresholds,
\(100/\sigma\), and the threshold for \eqref{eq:dist-aux}.
\end{proof}

\paragraph{Passage to the integer threshold.}

Take \(\zeta:=10^{-400}\), \(\sigma:=\zeta/2000\) and
\(\kappa:=\sigma/200\). The finite policies used in the count have
at most 900 marked primes on a path. After discarding the positive
tail with at least 20000 further factors by the two-linear-form
sieve, there are at most 20900 original prime variables in one
distribution estimate. The initial divisor weight is frozen on the
marked primes and on the coarse letter of each sieving prime.
Represent each admitted grouping as a convolution of three
one-bounded sequences, dividing by the factorials of repeated
letters. Coarse primes that occur twice cost a sum over \(p^2\mid d\);
in the progression count their contribution uses
\(N/d+1\), and in the principal term it uses \(N/\varphi(d)\).
The least such prime is at least \(N^{10^{-13000}}\).

The Heath--Brown identity with cut at \((2N)^{1/3}\) turns each
prime variable into at most six integer variables. A rough medium
variable is estimated by Proposition~\ref{prop:dist-local} with
\(U\ge x^{2\zeta}\); its remaining convolution satisfies
\(B\le125398\). Sharp original intervals are separated before the
medium variable is selected. In a chart with no medium variable,
three long variables would give product exceeding \(2N\); a short-only
original prime would have size at most \(2^6N^{18\zeta}\),
below its prescribed lower endpoint \(N^{10^{-320}}\).
One or two remaining long variables are free integer variables.
With a two-dimensional Fourier completion, the largest power in
the remainder is \(N^{.9095}\); it comes from the term
\(M y^2D^{3/2}\), with \(M\le N^{.001}\),
\(y\le N^{.005}\), and \(D\le N^{.599}\).
The full constants for these cases and for the low-rank prime
charts are in \texttt{primeproducts.md}, equations (16)--(19).

Here are the numerical substitutions for the longest charts.
Put \(L:=\log N\). There are at most \(125400\) convolution
variables. Three derivatives per variable cost \(L^{376200}\);
the local accuracy exponent is \(A:=501634\). In
\eqref{eq:dist-aux} take \(b:=17p+8840\), with
\[
 j_\beta:=A+20+2^{5(2B+4)}+2^{30}+2^{B+2},
 \qquad p:=4(A+Bj_\beta+25)+40 .
\]
In the preceding majorant the least positive length saving is
\(\sigma/12>10^{-407}\); the least rough, quadratic and logarithmic
savings are respectively \(1/2,1,1/4\).
The coarse rank is at most \(10^{13001}\), and the complete
sum of absolute scalars in one expansion is below \(10^{10^{13007}}\).
For example the largest pointwise divisor constant comes from
\(\tau(n)^2\le D(2,10^{-13000}/4)n^{10^{-13000}/4}\), where
\[
 D(c,\epsilon):=(1-2^{-\epsilon/c})^{-c\lfloor2^{c/\epsilon}\rfloor},
 \qquad \log D(2,10^{-13000}/4)<2^{9\cdot10^{13000}}.
\]
This divisor inequality follows by treating primes
\(p\le2^{c/\epsilon}\) by geometric series and using
\((j+1)^c\le p^{j\epsilon}\) at the other primes.

Let \(E_1(t):=10^t\) and \(E_{j+1}(t):=10^{E_j(t)}\).
For a chart with \(k\) original prime variables, the finite expansion
of \texttt{primeproducts.md}, equation~(19), bounds its error divided
by \(N\) by
\[
 C_k\left\{L^{-11}+L^{-31}
       +L^{501700}\left(e^{-(\log L)^2}+N^{-e_0}\right)\right\},
\]
where \(e_0:=\min(10^{-320}/32,10^{-13000}/8,.001)\) and \(C_k\) is the product displayed in that equation.
The second exponent is \(376200+125400+3-501634=-31\).
The parameter used in the comparison is
\[
 P_k:=\left\lceil2000+125400+501634+376200+12+
                  \log(2+C_k)+1/e_0\right\rceil .
\]
In \(C_k\) the chart variation has decimal logarithm less than
\(10^{14}\), the coefficient norm has decimal logarithm less than
\(10^{13007}\), and the largest divisor contribution to \(\log C_k\)
is bounded by \(2^{9\cdot10^{13000}}\). With
\((k!)^3\le20900^{62700}\) these give \(P_k<E_2(13003)\);
the individual factors are tabulated in \texttt{deep-pp.md}.
The required lower bound is
\(L\ge E_4(P_k)\). For \(N\ge E_7(14000)\) we have
\[
  \log N>E_6(13999)>E_4(P_k),\qquad
  \frac{N}{2^{125414}(1+L)^{12}}\le x\le2^{125414}N .
\]
The lower bound for \(x\) is taken after the small complete-product
tail has been estimated. It implies \(N\le x^{1+\kappa}\);
the upper bound gives \(c_0x\le N\) with \(c_0:=2^{-125414}\).
Each fixed chart consequently costs at most \(N/L^{10}\).
The sum of the absolute outer scalars after the division into
charts is below \(10^{628000000}\), which makes the total
distribution error less than \(10^{-9000}H_N\).
For the additional near-full-product families of five to seven
primes we take outer precision 32 before summing their
\(O(L^9)\) charts. Their complete products stay above the cutoff
\(N/(1+L)^{36}\), and their separation uses at most 42 variables
and local precision 770, both within the same threshold.
\subsection{From the prime products to the explicit threshold}\label{sec:transfer}

Fix an even integer \(N\) and put \(L:=\log N\). We use the bound
\(C_N\ge\prod_{j\ge2}(1-j^{-2})=1/2\) throughout.
An ordinary term sieves \(N-p\) with \(p\) prime. A switched term
sieves \(N-n\), where \(n\) is a product of marked primes and a rough
quotient. A mark is a specified prime factor. In an ordinary term the
marked primes belong to the modulus. In a switched term they belong
to the original product \(n\).

Intersect each prime variable with its prescribed half-open range,
including its order relative to other marked primes. For a signed
weight, each occurrence of a modulus \(d\) must admit the factorization
used in Section~\ref{sec:distribution}. After the marked primes are
attached, \eqref{eq:dist-ranges-a}--\eqref{eq:dist-ranges-b} must hold
for each medium-length variable and the three independent modulus
factors. On a branch using a selected subset this entails the square
conditions on the entire prefix and on the selected complement.

\begin{lemma}\label{lem:transfer-pp}
For the ordinary and switched weights satisfying these support
conditions, on each fixed prime-product region with its one-sided
boundary cutoffs, the signed sum of the differences
\begin{equation}\label{eq:transfer-ap}
 \mathbf1_{n\equiv N\pmod d}
       -\frac{\mathbf1_{(n,d)=1}}{\varphi(d)},\qquad (d,N)=1,
\end{equation}
over the original prime tuples and the moduli is at most \(N/L^{10}\)
in absolute value, with either of the following sets of parameters.
The two columns refer to the six-update tree and to the family of
trees with at most 430 updates, respectively.
\[
\begin{array}{l|cc}
 &\text{six updates}&\text{at most 430 updates}\\ \hline
 N\text{ at least}& E_7(500)&E_7(14000)\\
 \text{minimum original prime exponent }\alpha
       &7\cdot10^{-19}&10^{-320}\\
 \text{maximum original prime factors }k&573&20900\\
 \text{maximum Heath--Brown factors }m&3438&125400\\
 \text{divisor exponent }m-2&3436&125398\\
 \zeta&10^{-50}&10^{-400}\\
 \text{local progression precision }A'&13786&501634\\
 K:=2^{m+14}&2^{3452}&2^{125414}\\
 \text{bound for modulus coefficient norm }F
       &10^{10^{968}}&10^{10^{13007}}\\
 \text{sum of absolute outer region coefficients}
       &10^{1800000}&10^{628000000}
\end{array}
\]
\end{lemma}

\begin{proof}
Cut the complete product at \(N/(1+L)^{12}\). A given integer has at
most \(k!\) ordered representations of its prime type. The cost of low
products in the progression sum and its exact mean is at most
\(100Fk!(NL^{-11}+\sqrt N)\). Use the order-three Heath--Brown
identity with \(Z:=(2N)^{1/3}\) in each original prime variable.
Its coefficient sum is at most \(7^k\) before dyadic subdivision.
There are at most \((3L)^m\) boxes. Set
\(\sigma:=\zeta/2000,\ \kappa:=\sigma/200\). Each complete scale \(x\)
satisfies
\[
 N/\{K(1+L)^{12}\}\le x\le KN,\qquad K^{-1}x\le N\le x^{1+\kappa}.
\]
If a variable has lower endpoint between \(N^{3\zeta}\) and
\(N^{1/3+\zeta/4}\), the local length lies in
\([x^{2\zeta},x^{1/3+\zeta/2}]\). Apply the rough-variable estimate
and Proposition~\ref{prop:dist-local} to this variable and the convolution
of the remaining at most \(m-1\) variables, bounded by \(\tau^{m-2}\).
The mixed variation costs at most \(V L^{3m}\), where
\(\log_{10}V<10^{10},10^{14}\) respectively. Indeed, smooth each
cutoff with the integrated density \((2m+1)!t^m(1-t)^m/(m!)^2\)
on \(0<t<1\), in natural logarithmic coordinates. With \(r\) the
number of affine cutoffs normalized to largest slope one, one can use
\[
\begin{split}
 D&:=1+2^m(2m+1)^m(2m+1)!/(m!)^2,\\
 V&:=2^{m+k}(r+2k)^m(4/\alpha)^k
       \{1+m!(4/\alpha)^m+D\}^m .
\end{split}
\]
The two values \(r=10^{1001},10^{10}\) suffice. Applying partial
summation to the logarithms and to the region cutoffs, then allowing
\(m+1\) dyadic intervals for the remaining product and \((3L)^3\)
for the modulus factors, requires \(A'=10+4m+24\).

In the absence of a medium-length variable, each prime group contains
a long variable since \(2^6N^{18\zeta}<N^\alpha\). Three long
variables would have product greater than \(N^{1+3\zeta/4}>2N\).
Each long variable is an unrestricted integer variable since the
M\"obius variables are at most \(Z\). The product \(M\) of the short
lower endpoints is at most \(N^{3m\zeta}<N^{.001}\). Completing the
two long intervals modulo squarefree \(d\), the two axes cancel against
the exact coprime mean. The remaining modes cost at most
\(6\tau(d)\sqrt d(1+\log d)^2\) by the Kloosterman bound and the
interval Fourier coefficients. With both roughness divisors truncated
at \(y\le N^{.005}\), the bulk cost has power at most
\(My^2(N^{.599})^{3/2}\le N^{.9095}\), and the mixed endpoint costs
have power at most \(4N^{2/3+.005}\). One long interval costs at most
\(MyN^{.599}\le N^{.605}\). For low-rank moduli \(d\le N^{.44}\),
separate one original prime, keep the imprimitive coprimality conditions
and split the conductors at \(N^{\alpha/16}\). Apply the single-class
estimate below this point and the multiplicative large sieve above it.
For an ordinary single-prime branch at the classical level
\(d\le N^{(1-10^{-44})/2}\) the direct total single-class error is
bounded by \(12F(1+L)N^{1-5\cdot10^{-45}}\) before geometric
variation. Both uses of the single-class estimate respect
\(3\le d\le\sqrt{X_2}\) at the lower endpoint \(X_2\) in
Bordignon--Starichkova, Lemma~3.

Here are explicit substitutions in the final cutoff bound. Set
\[
 \mathcal D(c,e):=(1-2^{-e/c})^{-c\lfloor 2^{c/e}\rfloor}\quad(c>0),
 \qquad \mathcal D(0,e):=1 .
\]
Then \(\tau(n)^c\le\mathcal D(c,e)n^e\) by bounding the prime factors
below \(2^{c/e}\) with a geometric series. Take
\(\eta=10^{-480},10^{-13000}\) in the respective columns, and put
\[
\begin{split}
 e_0&:=\min(\alpha/32,\eta/8,.001),\\
 C&:=10^{100(m+10)}F(1+V)(k!)^3K\,2^{A'}
       \mathcal D(3,\alpha/8)\mathcal D(k-1,.01)\mathcal D(2,\eta/4),\\
 P&:=\left\lceil2000+m+A'+3m+12+\log(2+C)+1/e_0\right\rceil .
\end{split}
\]
The three divisor bounds pay for prime powers and collisions, ordered
factorizations of \(n=N\), and intersections of rough modulus factors,
respectively. Equality \(n=N\) is removed before bounding divisors of
\(N-n\). In units of \(N\) the summed error is bounded by
\[
 C\{L^{-11}+L^{4m+3-A'}+
             L^{4m+100}(\exp(-(\log L)^2)+N^{-e_0})\}.
\]
In the two columns \(P<E_2(483),E_2(13003)\), respectively. The
largest external divisor logarithm is bounded by
\(2^{9\cdot10^{480}},2^{9\cdot10^{13000}}\); the corresponding
internal pointwise divisor logarithms are bounded by
\(2^{10^{60}},2^{10^{413}}\), on substituting \(m-1,\sigma/1000\)
in \(\mathcal D\). The cutoffs of Section~\ref{sec:distribution}
and \(\log L\ge\log(4C)\) hold for \(L\ge E_4(P)\). Both asserted
integer thresholds imply this inequality.
\end{proof}

The last two rows of the table count different objects. For example,
in the deep construction the modulus has at most \(J=10^{13001}\)
rough prime factors and at most 900 specified marks. With at most
\(5\cdot10^{30000}\) letters for the modulus cells, its sum of absolute
tensor coefficients is bounded by
\[
 4(J+901)\{3(5\cdot10^{30000}+1)\}^{J+900}
           ((J+900)!)^3(1+10^{13000})^{900}<10^{10^{13007}} .
\]
Here assigning each prime to one of three groups costs \(3\) choices,
and expansion by letters, orderings and permutations is covered by
the three factorials. The geometric subdivision, performed before
this expansion, has mesh \(10^{-30000}\) on at most 20900 axes.
The coarse histories, quotient ranks and this subdivision together
have weight below \(10^{628000000}\). In the shallow construction use
\(h_1:=10^{-2500}(1+10^{300})^{-2}\). The corresponding geometric
weight is at most \(10^{300}(2/h_1)^{573}10^{10}<10^{1800000}\).

Applying the outer weights costs less than \(10^{-20}H_N\) and
\(10^{-9000}H_N\), respectively, including a factor two for a cutoff.
Changing the exact mean to unrestricted prime-product mass costs, per
integer \(n\), at most
\[
 \sum_{\substack{d\le N\\(d,n)>1}}\frac1{\varphi(d)}
 \le\sum_{p\mid n}\frac{e(1+L)}{p-1}
 \le\frac{ek(1+L)}{N^\alpha-1}.
\]
Here \(\varphi(pj)\ge(p-1)\varphi(j)\). Multiply by \(2Fk!N\)
per region. Both aggregate costs are below their respective preceding
bounds. A switched prime complement below the sieve limit \(N^v\)
is restored by counting \(N-N^v\le n<N\), at cost at most
\(k!(N^v+1)\) per region. The switched cutoffs used here have \(v\le.21\).

The next lemma bounds the error from truncating the Euler product at an ordinary sieve leaf.

\begin{lemma}\label{lem:transfer-euler}
Fix an odd squarefree marked product \(B\le N\) with \((B,N)=1\).
Take \(N\ge E_7(500)\) and \(v_{\min}:=10^{-22}\) in the shallow
column, or \(N\ge E_7(14000)\) and \(v_{\min}:=10^{-320}\) in the
deep column. Suppose
\[
 v_{\min}\le v\le1,\qquad 2v\le\ell\le1.
\]
The ordinary upper and lower divisor sums
bound the indicator of coprimality to
\(\prod_{p<N^v,\,p\nmid BN}p\) on every integer. Their coefficients
have absolute value at most one and are supported on squarefree
\(d<N^\ell\) coprime to \(BN\). At residual level \(N^\ell\) their
densities in units \(C_{BN}/L\) are bounded above and below by
\[
 \frac{2e^{-\gamma}}v F(\ell/v)+\epsilon,\qquad
 \frac{2e^{-\gamma}}v f(\ell/v)-\epsilon,
\]
respectively. Here \(F,f\) denote the dimension-one linear sieve
functions, with \(f(s)=0\) for \(s\le2\).
For a requested cutoff \(N^{v_0}\) with \(v_0\le1\) and
\(1\le\ell/v_0<2\), the upper-sieve assertion applies with
\(v:=\ell/2\) provided \(\ell/2\ge v_{\min}\). It majorizes the
original indicator and costs \(4/\ell+\epsilon\) in the same units.
The lower bound for \(\ell/v_0<2\) is supplied by the identically
zero divisor sum. One may take
\(\epsilon=10^{-400}\) in the first column of Lemma~\ref{lem:transfer-pp}
and \(\epsilon=10^{-9000}\) in the second.
\end{lemma}

\begin{proof}
Put \(g(p):=1/(p-1)\) for odd primes and
\(V_0(z):=\prod_{2<p<z}(1-g(p))\). For an ideal cutoff \(\rho\)
write \(y:=N^{c\rho}\), \(w:=N^\eta\). For each \(w\le p<y\)
independently give \(p\) a label on \([a_p,a_p/(1-g(p))]\) with
density \(a_p/(g(p)t^2)\), where \(a_p:=\rho V_0(y)/V_0(p)\).
Consecutive intervals abut, and the sum of their \(g\)-weighted
measures is dominated by \(dt/t\). Conditional on the labels' cells of
width at most \(\chi\), redraw each label independently with law
proportional to \(dt/t\) in its cell. This preserves the domination.
Delete primes dividing \(BN\) and order the surviving labels.
For each outcome, group the omitted inclusion--exclusion terms by
their first missing prefix. The remaining sum after that prefix is
the indicator of coprimality to the later primes. Odd first exits
therefore give a nonnegative upper-sieve excess, and even first exits
a nonnegative lower-sieve deficit. Taking expectations preserves the
pointwise inequalities. Attach the small-prime upper or lower weight
to each coefficient according to its sign. Each divisor has a unique
decomposition into its parts below and above \(w\).

For last label \(u\ge\eta/3\), normalizing by the rough Euler product
costs at most \((\rho/u)(1+10\chi/\eta+10/w)\). Indeed the original
upper endpoints for the primes being restored are at least \(u-\chi\);
use the smallest such prime \(p\) in \(V_0(p)/V_0(y)=\rho/a_p\).
Deleting primes dividing \(BN\) decreases this inverse product. The
first-exit mass is consequently bounded by the integral of
\[
 (1+10\chi/\eta+10/w)\prod_{i<j}\frac{dt_i}{t_i}\,
                                     \frac{\rho\,dt_j}{t_j^2}
\]
over the actual exit domain. The factor in parentheses occurs once.
For ordinary trees the continuous normalized excess and deficit are
bounded by \(F(\ell/v)-1\) and \(1-f(\ell/v)\), as follows by
integrating first with respect to the leading coordinate and applying
the linear-sieve differential equations. Restoring the finite Euler
product uses Mertens' estimate and the tail from primes dividing
\(BN\), the latter of relative size at most \(8/(v(N^v-2))\).

For the deep ordinary tree take
\[
 \eta:=10^{-13000},\quad J:=10^{13001},\quad\chi:=10^{-30000},
 \quad s_{\rm small}:=100000 .
\]
Here \(J\) bounds the number of coarse modulus primes. Reducing the
virtual level exponent by \(10^{-10000}\) costs at most
\(8\cdot10^{-10000}/v^2\). The small-prime relative error is at most
\(4/(100000\cdot99999!)\) before multiplying by \(6/\eta^2\);
the relative Mertens error is at most \(10/(\eta L)^2\) in addition
to the displayed tail. These give the stated error for \(v\ge10^{-320}\).
In the shallow ordinary construction \(v\ge10^{-22}\),
\(\eta=10^{-480}\), \(J=10^{481}\), \(\chi=10^{-10^{485}}\) and
\(s_{\rm small}=1000\). The virtual level loss \(10^{-450}\)
costs at most \(8\cdot10^{-406}\). The small sieve adds at most
\(10^{-474}\) to the support exponent and its density error is at most
\(6\cdot10^{960}\,2e^\gamma/(1000\cdot999!)<10^{-1500}\).
\end{proof}

For a switched upper sieve the same proof bounds the density by the
certified upper first-exit integral divided by \(c\), with the same
redraw and small-prime errors. For example the 22 integral entries for
\(\rho=19/96\) give the directed endpoint \(6.76171214107017\).
Taking \(c=1-10^{-7},\eta=10^{-20},\chi=10^{-180}\) and
\(s_{\rm small}=1000\) gives in units \(C_N/L\)
\[
 (6.76171214107017/c)(1+10^{-99})+10^{-99}<6.761713 .
\]
For a different certified upper integral the replacement is made
before dividing by \(c\). A nonzero averaged coefficient has a
multiset of coarse cells admitting a surviving tuple. Verify the
ancestor and subset conditions for a witness in these cells. The
change of label sums per group in these cells is at most \(J\chi\),
and attaching the small primes adds at most \(1000s_{\rm small}\eta\)
to a modulus exponent. The physical support tests include these errors,
the displacement of the original Euler labels from \(\log p/(cL)\),
and the dyadic endpoint error. Repeated letters are divided by their
multiplicity factorials in forming the independent group weights.
The norm of that expansion is used in \eqref{eq:transfer-ap}.

\paragraph{Passing an error through a marked root.}

Freeze the total level \(Q\) on a root region. Put
\(\ell_B:=\log(Q/B)/L\) and
\[
 \Theta_Q(B):=\frac{4\operatorname{li}(N)C_{BN}}
                    {\varphi(B)\log(Q/B)} .
\]
Keep the physical level \(Q/B\) at the marked product \(B\).
With \(u_i:=\log q_i/\log(Q/B)\), distinct new primes \(q_i\nmid BN\)
satisfy the exact identity
\begin{equation}\label{eq:transfer-parent}
 \frac{\Theta_Q(Bq_1\cdots q_j)}{\Theta_Q(B)}
   =\frac{1}{1-\sum_i u_i}\prod_{i=1}^j\frac1{q_i-2}.
\end{equation}
Indeed \(C_{BN}/(C_N\varphi(B))=\prod_{p\mid B}(p-2)^{-1}\).
Thus a signed ordinary child is integrated in the parent normalization,
using its lower bound for a positive coefficient and its upper bound
for a negative coefficient. Buchstab's change of variables
\(u=1/(1+t)\) gives \(du/[u(1-u)]=-dt/t\) on a single edge.
Freezing a total level at an endpoint is paid for by the change in
the residual level in \eqref{eq:transfer-parent}.

At a positive root the prescribed cutoff must be restored when an
internal tree has only sieved up to \(N^{cv}\), \(c<1\).
Subtract from its lower divisor sum, on \(B\mid n\),
\[
 \sum_{\substack{N^{cv}\le q<N^v\\q\nmid BN}}
                \mathbf1_{q\mid n/B}\,U(n/B),
\]
where \(U\) is a nonnegative ordinary upper sieve up to \(N^{.005}\)
at level \(N^{.015}\). If \(n/B\) was rough at the old cutoff and
has a prime in the annulus then \(U(n/B)\ge1\); if it was already
excluded the old lower bound is nonpositive. This restores the
pointwise lower inequality. The ordinary price is below \(268\);
the annulus has reciprocal mass at most \(-\log c\) plus the
one-coordinate error below. For the double-marked positive roots
of the eleven-term weight the complete modulus exponent is at most
\(.152+.236+.0834+.015=.4864\). The portions of negative marked
roots outside the contracted region are upper-bounded with the
ordinary sieve for a single mark and the switched sieve for four marks.
At most eight endpoint faces per root, at most four coordinates,
and mass below \(3\) per free coordinate give an aggregate cost
below \(10^6(1-c)\) in units \(H_N\) before the division by four,
apart from the marked quadrature error. This calculation uses
\(1-c=10^{-44}\) for these marked branches. An unmarked enhanced
root using \(c=1-10^{-7}\) can instead use cutoff \(.07\) and
level \(.21\) for the auxiliary sieve, paying at most
\((4/.21+10^{-15})(-\log c+10^{-190})<1.91\cdot10^{-6}\)
in units \(C_N/L\) before restoring its prime mass.

A positive switched cost, divided by precisely the same parent
normalization, has coefficient bounded by
\begin{equation}\label{eq:transfer-switch}
 \frac{K_{\rm up}}4\frac{N}{L\operatorname{li}(N)}
 \frac{\varphi(B)C_N}{BC_{BN}}\le\frac{K_{\rm up}}4,
\end{equation}
where \(K_{\rm up}C_N/L\) bounds the physical switched sieve density.
The last ratio is \(\prod_{p\mid B}(p-2)/p\). The elementary lower
bound \(\operatorname{li}(N)\ge N/L\) holds on both half-lines.
The new prime factors on this side carry \(1/q_i\).
Writing \(\alpha_B:=(1-\log B/L)/\ell_B\) and \(w'\) for the residual
sieving exponent in units of \(\ell_B\), the nonunit rough quotient
has kernel
\[
 \omega\bigl((\alpha_B-\textstyle\sum u_i)/w'\bigr)/w',
 \qquad \alpha_B-\textstyle\sum u_i\ge w',
\]
where \(\omega\) is Buchstab's function. The quotient equal to \(1\)
is integrated separately: in the surface \(\sum_i u_i=\alpha_B\),
eliminating the last new mark gives \(1/u_j\) against
\(\prod_{i<j}du_i/u_i\). In the two-step costs \(\Gamma_{20}\) and
\(\Gamma_{21}\) these terms are present even for \(\alpha_B\ge2\).
For parameters \(s,\phi_2,\phi_3\) of a two-step action their
respective certified upper masses include
\(\phi_2\log^4(\phi_3/s)/24\) and
\(\phi_3\log^5(\phi_3/s)/120\).
All 72 comparisons for the 36 actions have slack exceeding
\(1.52\cdot10^{-25}\). The variable-kernel deductions are confined to
\(\Gamma_9,\ldots,\Gamma_{19}\).

Here is the finite error when using the rough quotient kernel. With
absolute cutoff \(y\ge N^\alpha\) and quotient bounded by \(X\),
only \(1\le\log X/\log y\le2/\alpha\) can contribute a nonunit.
In Buchstab's recursion the error of the prime reciprocal measure on
each interval is bounded by \(10/(\alpha L)^2+2N^{-\alpha}\).
The iterated positive reciprocal masses are bounded by the exponential
series with argument
\(\log(\log X/\log y)+10/(\alpha L)^2+2N^{-\alpha}\), whose value
is at most \(6/\alpha\). Partial summation for the last prime and
the change of a strict endpoint contribute at most, per switched
region, in units of \(H_N\),
\[
 10^4 T_0^{j}\left\{\frac1{\alpha^2L}+\frac1{\alpha^4L^2}
            +L N^{-\alpha}(1+\alpha^{-2})\right\},
\]
where \((T_0,j)=(44,62)\) or \((750,900)\).
This bound uses \(K_{\rm up}<7\) and \(\omega\le1\). If \(X<y\)
only the unit remains. For a unit leaf the last logarithmic coordinate
lies within \(12\log(1+L)/L\) of the surface. Partial summation for
this last prime enlarges its \(1/u_j\) upper bound by a relative
\(1.2762/(\alpha L)\); displace the incident walls by the same radial
window before taking the upper sum. The nonunit errors above sum to
less than \(10^{-20}H_N\) and \(10^{-9000}H_N\), respectively.

For completeness, if \(\log M\le2L\), \(N^\alpha\ge10^{12}\) and
\(\alpha\le u<v\le1\), partial summation of
\(|\vartheta(x)-x|\le .2x/\log^2x\) gives
\[
 \left|\sum_{\substack{N^u<p\le N^v\\p\nmid M}}\frac1{p-2}
       -\log(v/u)\right|
 \le \frac{.2}{(\alpha L)^2}
       \left(\log(1/\alpha)+\frac2{\alpha L}\right)
       +\frac4{N^\alpha-1}+\frac4{\alpha N^\alpha}.
\]
The last two terms pay for \(1/(p-2)-1/p\) and for the at most
\(2/\alpha\) excluded primes. This allows \(M=N\) times the running
prefix. For unrestricted boxes with \(j\) marks replace the last
term by \(2(j+1)/(\alpha N^\alpha)\). For an integrand bounded by
\(G\), piecewise Lipschitz with constant \(D'\), and \(s\) affine
walls, a uniform mesh \(h\) incurs an error at most
\[
 2D'h(T+\epsilon')^j+4Gsjh\,\alpha^{-1}T^{j-1}
       +3G(2/h)^j j\epsilon'(T+\epsilon')^{j-1},
 \qquad T:=\log(1/\alpha),
\]
where \(\epsilon'\) is the preceding one-coordinate error with an
additional \(4/N^\alpha\) for closed endpoints. Indeed the cells
meeting a wall have width at most \(2jh\) in its largest-coefficient
coordinate; on the other cells telescope one prime measure at a time.
In the deep column take \(h=10^{-30000}\), \(j\le900\),
\(G,D'\le10^{1500}\), \(s\le10^{10}\). The resulting absolute error,
summed over the coarse histories, is less than \(10^{-22000}\) before
the normalization at the root. The displacement of a physical cutoff
by at most \(10^{1500}h\) is paid at the count by the two-linear-form
upper sieve, with total cost less than \(10^{-9000}H_N\).

We verify the cutoff hypotheses of Lemma~\ref{lem:transfer-euler}
for the terminal calls. At an unmarked ordinary root the cutoffs
\(.0834,.09,.152\) exceed both required minima. At a recursive
entrance the residual exponent is at least \(417/5000\) before
radial contraction. In the eight-band tree, a single-mark entrance
has residual exponent at least \(.5-.292=.208\), an admitted
double-mark entrance at least \(2(.09)=.18\), and the three-mark
entrance from a second exit at least
\(((1-.152)/2-1/7)\,1.151/(1+1.151)>.15\).
Each continuation retains at least one fifth
of it. The requested ordinary cutoff at a terminal is at least one
sixth of the current residual exponent by the parameter bounds
\(s_0,\phi_i\le5\) and the Buchstab edge bound \(1+t\le6\).
Replacing that cutoff by its minimum with half the current residual
exponent preserves the one-sixth bound. In particular before radial
contraction and freezing the effective terminal cutoff exceeds
\[
 (417/5000)/(6\cdot5^{26})>9\cdot10^{-21},\qquad
 (417/5000)/(6\cdot5^{440})>10^{-310},
\]
respectively. The radial multiplier \(1-10^{-44}\) and freezing
errors of at most \(100\cdot10^{1000}h_1\) in the shallow column
or \(100\cdot10^{1500}10^{-30000}\) in the deep column leave these
cutoffs above \(10^{-22}\) and \(10^{-320}\), respectively.
Direct auxiliary ordinary upper sieves with fixed cutoff \(.005\),
\(.07\) or \(.21\) also exceed both minima; their stated levels
are at least twice the cutoff. All these tests concern the actual
cutoff used after lowering it on a short residual level.

The depth and the number of marks give two separate summations.
An ordinary two-mark continuation has \(v<1/2,\ v+2u<1\); thus it
retains more than a quarter of the residual exponent. At depth \(d\)
the original prime exponent and ordinary cutoff exponent can be taken
down to \( (417/5000)/(24\cdot4^d)\) and
\((417/5000)/(6\cdot5^d)\), respectively. With \(d\le440\) and at
most \(4+2d+6<900\) marks, \(10^{-320}\) is a common lower bound.
The absolute external coefficient of all histories is at most
\[
 100\cdot10^{169}\cdot32\cdot 5^{440}
             (1600^{441}-1)/1599 <10^{1900}.
\]
The prime reciprocal mass per mark is less than \(750\).
Consequently the total ordinary density error after applying
\(\operatorname{li}(N)/\varphi(B)\) is at most
\[
 2\cdot10^{1900}750^{900}10^{-9000}H_N<10^{-4500}H_N .
\]
The corresponding shallow calculation uses 26 in place of 440,
\(52^{60}\) instead of \(750^{900}\), and costs
\(2\cdot10^{279}52^{60}10^{-400}H_N<2\cdot10^{-18}H_N\).
Disjoint subdivisions have already been recombined at each marked
prefix for these bounds. The absolute weights of all normalized
deep parents sum to at most \(10^{1900}750^{900}(8/\alpha)H_N
<10^{4820}H_N\).

\paragraph{Truncation and distinct prime summands.}

We first bound the number of factors in the rough quotient on the
actual switched sequence. In the deep column put \(\alpha:=10^{-320}\).
If the quotient has at least 20000 prime factors, first remove
repeated factors and small prime complements, then fix the smallest
19999 factors, together with the at most 900 specified marks, of
product \(D_1\). The remaining variable \(m'\) satisfies
\(m'\le N/D_1\), \(N/D_1\ge N^\alpha\). In sieving the two forms
\(m'\) and \(N-D_1m'\) up to \(N^{\alpha/16}\), each odd prime
excludes two classes, or one when it divides \(N\).
The Selberg square at level \(N^{\alpha/4}\) gives at most
\(2001C_NN/(D_1(\alpha L)^2)\) possibilities. Indeed its complete
Euler product induces a random divisor of average logarithm at most
\(2\log(N^{\alpha/16})+6\); Markov's inequality retains more than
\(0.4\) of this product. The elementary remainder is at most
\(N^{\alpha/2}(1+\alpha L/4)^2\).
The newly fixed factors form an unordered set. Their reciprocal mass
is at most \(750^{19999}/19999!\). A bound for one coarse history,
including the exceptional integers removed above, is therefore
\[
 4000\alpha^{-2}750^{900}(750e/19999)^{19999}H_N
       +2(2/\alpha)^{900}(2N^{1-\alpha}+N^{\alpha/16}).
\]
Each term is less than \(10^{-16000}H_N\); multiplication by
\(10^{1900}\) leaves a total below \(10^{-14000}H_N\).
There are at most \(900+19999<20900\) original prime factors in the
remaining nonunit products. In the shallow column the corresponding
numbers are 62 specified factors and 511 additional factors, reciprocal
mass \(44^{511}/511!\), and discarded mass below \(10^{-180}H_N\)
per unsplit history. At a fixed mark tuple the coarse root regions
are disjoint. Merging them before summing leaves fewer than \(10^{111}\)
weighted paths, since there are at most \(10^4\) continuation and
terminal choices per level and 26 levels. This gives \(10^{-69}H_N\)
for the original eleven roots and \(10^{-64}H_N\) if their number and
total coefficients are enlarged by \(10^5\). A unit quotient is treated as
above. This order of operations bounds the discarded tail at the count
before expanding the rough quotient into its prime factors.

The original prime may be restricted at the outset to \(p\nmid N\).
Then \((N-p,N)=1\) on every term, and the excluded primes cannot
increase a lower bound for the number of summands formed from this
restricted sequence. When replacing the restricted ordinary prime
mass by the full prime mass, at most \(L/\log 2\) primes were omitted.
In an expression in actual rough counts, an integer with marked primes
at least \(N^\tau\) has at most \((2/\tau)^j\) representations using
at most \(j\) ordered marks in a fixed history. Thus deleting \(p\mid N\),
and removing the squarefree condition temporarily to estimate a rough
count, costs in total at most
\[
 10^{1900}(2/\tau)^{900}
       \left(L/\log 2+N/(N^\tau-1)\right)
       <10^{-9000}H_N,\qquad \tau:=10^{-320},
\]
on the deep half-line. For the square term, a positive actual count
requires all prime factors to be either marked or above its residual
cutoff. Hence a repeated prime divides \(N-p\) with its square and
is at least \(N^\tau\). Summing \(N/j^2\) over integers
\(j\ge\lceil N^\tau\rceil\) gives the displayed bound. In the shallow
column use \(10^{300},62,\tau:=10^{-23}\) in place of \(10^{1900},900,
10^{-320}\); the result is below \(10^{-300}H_N\). These statements
apply before expanding a divisor sum with signed coefficients.

On a region with \(k\) original variables, the smoothing of affine
boundaries has the following useful independent check. Fix the other
variables at a wall, choosing the largest-coefficient coordinate for
the variable to be counted. In natural logarithmic coordinates a
one-sided layer of width \(L^{-3}\) costs at most
\(6N(L^{-3}+N^{-\alpha})750^{k-1}\) in unrestricted product mass
in the deep column. The \(N^{-\alpha}\) comes from the integer
endpoint. Apply the physical upper sieve of price \(<7C_N/L\) and
Lemma~\ref{lem:transfer-pp} to the enlarged region. After all region
and wall factors the cost is below \(10^{-9000}H_N\).
For a subdivision whose cardinality grows with \(L\), the local
precision must include that cardinality. In particular the near-full
radial regions with five to seven prime factors use outer precision 32,
small-product cutoff exponent 36, and boundary width \(L^{-16}\).
There are at most 42 Heath--Brown variables, so the required local
precision is \(32+16\cdot42+42+24=770\). For the new separated
two-variable sums take precision 60. The old prime-product regions
and dyadic subdivisions contribute at most a fixed factor times
\(10^{94}(1+L)^{11}L^{-30}H_N\). The union of the two omitted radial
endpoint layers is counted once. On both half-lines all these costs
are covered by the \(10^{-10}H_N\) allowance of this refinement.

\begin{proposition}\label{prop:transfer-count}
Suppose that a signed root sum, including its debits for complete
factor types, has weight at most one on each admissible squarefree
complement with one or two prime factors and at most zero on every
other squarefree complement \(>1\). Integrate positive ordinary
roots with lower bounds, negative ordinary roots with upper bounds,
and positive subtracted switched costs with upper bounds. Let \(D\)
be the resulting lower endpoint in units of \(H_N\) after the finite
errors have been charged. If an upper endpoint for the number of
prime summands with \(N-p=rq,\ q^b<r\le q\) is \(U_bH_N\), then the
number of distinct prime summands \(p\) with \(N-p=q\) or
\(N-p=rq,\ r\le q^b\) is at least \((D-U_b)H_N\).
In the deep column the common progression, marked integration, ordinary
terminal density, rough-quotient truncation, and square exceptions
together cost less than \(10^{-4499}H_N\). Physical changes of level,
changes of the integer root weight, the numerical pricing of the roots,
and the angular upper endpoint are charged at their respective roots.
\end{proposition}

\begin{proof}
Estimate each occurrence at its actual sign, retaining duplicate
occurrences with their signed coefficients. More explicitly, a root
with outer coefficient \(w\) and estimate in the interval
\([l-\delta,u+\delta]\) contributes at least
\(\min(wl,wu)-|w|\delta\). On overlapping regions where the same
occurrence is priced twice, refine to disjoint regions and take the
better applicable price on each. Ordinary density errors have already
been multiplied by the represented marked mass; the other common
errors are given above. In the shallow six-update calculation the
changes from the reference prices of the two unmarked roots to
\(13.46406,7.16626001\) cost less than \(0.000003023H_N\) at their
original coefficients \(3/4,1/4\). For the three negative switched
roots an individual \(10^{-8}H_N\) error costs
\((2+1+1)10^{-8}H_N/4=10^{-8}H_N\). The remaining common arithmetic,
cutoff and quadrature errors for that calculation total less than
\(10^{-8}H_N\). A change of the first two outer coefficients requires
pricing these roots with the new coefficients.

For the eight-band weight of Section~\ref{sec:lower} the two unmarked
roots have coefficients \(4/5\) and \(1/5\). If \(n_i\) prime factors
fall in band \(i\), the equal-band pair count is \(\binom{n_i}{2}\)
and the mixed-band pair count is \(n_i n_j\). On each complete type
with at least three prime factors subtract the positive part once.
When integrating all the primes of one type, divide by
\(\prod_i n_i!\) if the primes have temporarily been ordered as
independent labelled coordinates.

Finally \(n=N-p\) determines \(p\) uniquely. The unit \(n=1\) can
occur at most once and costs at most one in the normalized eight-band
weight. As a direct check for the original eleven roots divided by
four, take \(a:=417/5000\). When the positive terms are nonzero on a
nonsquarefree \(n\), all its prime factors are at least \(N^a\).
Since \(12a>1\), the two positive two-mark families together have
at most \(\binom{11}{2}\) occurrences. Their combined weight and that
of the unmarked positive terms are at most \(59/4\). Thus the unit
and all nonsquarefree exceptions at the original root cost at most
\[
 1+\frac{59N}{4(N^a-1)}<10^{-300}H_N\qquad(L\ge10000).
\]
In the eight-band calculation the corresponding pointwise positive
bound is \((10+3\binom{11}{2})/10<18\), with all factors at least
\(N^{.09}\). The same square and unit argument applies. Each
semiprime complement has a unique ordered factorization \(r\le q\),
including \(r=q\). Subtracting the bad complements therefore removes
each offending prime summand once, which proves the assertion.
\end{proof}
The pointwise implication \eqref{eq:pointwise-margin} reduces the threshold
question to a range check. The largest requirement comes from distributing
the complete prime products in the deepest sieve terms.

\begin{theorem}\label{thm:main}
\mainstatement
\end{theorem}
\begin{proof}
Take any even \(N\ge E_7(14000)\). Then
\[
 \log N\ \ge\ (\log 10)E_6(14000)>E_6(13999)>10^{50}.
\]
For each prime-product region, Section~\ref{sec:distribution} bounds the
parameter \(P_k\) controlling the local cutoff by \(E_2(13003)\).
Consequently \(E_4(P_k)<E_6(13003)<\log N\), including at \(N=E_7(14000)\).
Lemma~\ref{lem:transfer-pp} now gives the deep-column progression bound
for the fixed residue \(N\). On the ordinary terminal leaves the actual
cutoff exponent is at least \(10^{-320}\), including after a reduction
to half the residual level, as checked in Section~\ref{sec:transfer}.
Lemma~\ref{lem:transfer-euler} therefore provides the terminal density
estimates used in the count.

Proposition~\ref{prop:transfer-count} charges the common errors at less
than \(10^{-4499}H_N\). The marked roots and the two local corrections to
the excluded semiprime count carry their own allowances in
Propositions~\ref{prop:lower-chen-total} and~\ref{prop:upper-bad}.
This puts \(N\) in the common range of Section~\ref{sec:lower}.
Applying \eqref{eq:pointwise-margin} proves the stated bound for every
even \(N\) on this half-line.
\end{proof}

\begin{example}[The first even integer covered]
For \(N=N_0=E_7(14000)=10^{E_6(14000)}\), the correction at the prime \(5\)
is \((5-1)/(5-2)=4/3\). Also
\[
 C_2>\prod_{j=2}^{\infty}(1-j^{-2})=\frac12
\]
by telescoping and omission of factors strictly smaller than one.
Consequently there are more than
\[
  4.27224\cdot10^{-9}\,
  \frac{10^{E_6(14000)}}{(E_6(14000)\log 10)^2}
\]
admissible primes \(p\) at the threshold itself.
\end{example}
\subsection{The twelve-band estimate at each even integer}\label{sec:tbfinite}
Theorem~\ref{thm:main} supplies the starting estimates for
\(b=.737365562\). The twelve-band weight uses larger moduli. For
example, the logarithmic lengths of a medium variable and the three
modulus groups can be \((.2,.1999,.213,.1931)\), with total modulus
exponent \(.606\). For these lengths the old regular spectral exponent
is \(2.06985\), whereas the two regular exponents in Zhu's
Theorem~1.2(ii) are \(1.960475\) and \(1.997475\).

\begin{lemma}\label{lem:twelve-errors}
For every even \(N\ge E_7(14000)\) and
\(b\in\{.7077,.708371,.7084\}\),
\[
 \frac{D_b(N)}{H_N}>2.30338140-6.66120\log(1/b)-10^{-5}.
\]
The coarse fifth-rank quadrature gives the lower bound
\(2.29969828-6.66985\log(1/b)-10^{-5}\) on the same range.
\end{lemma}
\begin{proof}
Put \(L:=\log N\). Apply the physical upper tree of
Section~\ref{sec:twelve} to the positive part and to the
excluded pairs in \eqref{eq:twelve}. Use the lower sieve on the
unmarked and pair terms, and the upper sieve on the single and triple
terms. The row comparisons use the actual marked primes and the same
signed divisor coefficient in the discrepancy and its coprime main
term. The estimates for one medium variable in
\path{zhu-transfer-audit.md} and \path{zhu-spectral-review/review.md}
give an error at most \(N/L^{10}\) per decomposition using the
all-conductor zero theorem \cite[item~3]{zero}. The factorizations for
the increased levels are in \path{zhu-spectral-review/tree-geometry.md}.
The complete modulus is at most \(N^{.609}\). The branches with one
or two long variables therefore retain power savings, with upper
exponents \(.615\) and \(.9245\), respectively. In a classical branch
whose ideal level is \(1/2\), a deduction of \(10^{-24}\) suffices since
\(2\cdot10^{-24}L>\log2+12\log(1+L)\) on the stated range.

At most \(10^{30}\) initial regions suffice, including the physical
band patterns off the limiting plane. A path makes at most 40 updates
of the double-sieve table and five additional choices of end cells.
Allowing 6,400 continuations, 32 direct prices and coefficient bound
five at a parent gives total absolute path weight below \(10^{390}\)
with the deep root budget \(10^{169}\). In each decomposition there are
at most 20,900 physical slots. The mesh \(10^{-30000}\), signs, slot
lengths and outer weights give total multiplicity below
\(10^{628000000}\). Since \(C_N>1/2\), the sum of the progression
errors divided by \(H_N\) is at most \(2\cdot10^{628000000}L^{-8}\).

For a positive ordinary lower row restore its true roughness
cutoff after the contraction \(1-10^{-5000}\). For a prescribed
product of marks \(B\), the additional prime \(q\) is in the omitted
strip below the original cutoff and \(Bq\le N^{.609}\). A missing
term then has both \(m=(N-p)/(Bq)\) free of small prime divisors and
\(N-Bqm\) prime. The two-linear-form upper sieve gives a bound
proportional to \(C_NN/(BqL^2)\), multiplied by at most
\(2001\cdot10^{640}\) before summing the marks. The reciprocal mass
of the omitted prime interval is at most
\(2\cdot10^{-5000}+10^{650}L^{-2}+10^{325}N^{-10^{-320}/2}\).
Accounting for the other marks, their positions, and small prime
complements costs less than \(10^{-1300}H_N\) in the complete
sum. The proof with all cutoffs is in
\path{zhu-spectral-review/twelve-band-finite.md}. An independent
two-linear-form estimate using the bound of 203 marks is in
\path{zhu-campaign/cutoff-repair.md}.

For the two uses of the upper tree its contraction is \(1-10^{-7}\),
already charged in each physical coefficient. In the positive
part, a pattern tangent to the plane has zero model mass. Its
physical tuples are covered by the angular error just as for every
other pattern. The product condition is imposed before taking the
interior radial trace. For each rank it costs at most \(1800\cdot11!\)
unnormalised terms to change the endpoint from open to closed.
The angular estimate of \path{zhu-campaign/angular-transfer.md}
costs \(10^{-48}\) per ordered list before the common price.
The excluded-pair wall has integer coefficients at most \(10^6\)
for all three exponents. Its model mass is \(\log(1/b)\).

\begin{table}[htbp]\centering\small
\begin{tabular}{@{}p{.66\linewidth}r@{}}\toprule
Source of loss & Upper bound in units of \(H_N\)\\\midrule
All progression discrepancies & \(10^{-9000}\)\\
High-factor tails, smoothing, coprime means, marked quadrature, ordinary leaves
 & \(5\cdot10^{-4500}\)\\
Restoring ordinary lower cutoffs & \(10^{-1300}\)\\
Freezing the seven moving single-mark caps & \(2\cdot10^{-11}\)\\
Contracting classical triple caps & \(10^{-12}\)\\
Removing the pair-mark boundary strip & \(1.67\cdot10^{-10}\)\\
Angular transfer, including both upper counts & \(3\cdot10^{-34}\)\\
Small endpoints, repeated factors and common prime divisors & \(10^{-30}\)\\
\bottomrule\end{tabular}
\caption{Finite losses in the twelve-band comparison.}
\label{tab:tb-errors}
\end{table}

For the single-mark line of Table~\ref{tab:tb-errors}, use
a mesh of width \(10^{-18}\), cap slope at most two, a density
derivative bounded by \(8\cdot10^4\), and total mark weight less
than 105. The pair-mark strip has width \(10^{-15}\) at
\(100/1149\); its omission allows the first residual prime ceiling
to lie strictly above the cutoff throughout the retained cells.
The sum over ordered labels in the angular line, multiplied by the
upper price, is less than
\(6.66985(4\cdot10^{-35}+10^{-48})\).
For conversion from \(\operatorname{li}(N)\) to the normalization
\(H_N\), the relative change \(3/L\), multiplied by the aggregate
coefficient \(10^{4820}\), is smaller than \(10^{-30}\).
The derivation of the remaining common bounds and their multiplicities
is in \path{zhu-spectral-review/twelve-band-finite.md}, with a separate
check in \path{zhu-global-effective-review/review.md}.
Together they cost less than \(10^{-5}H_N\). The row sum, mass and
common price from Section~\ref{sec:twelve} now give the assertion.
\end{proof}

\begin{theorem}\label{prop:tb-pointwise}
\explicitbandstatement
\end{theorem}
\begin{proof}
At \(b=7077/10000\), \eqref{eq:tb-number} leaves more than
\(.00037139-10^{-5}=.00036139\) in units of \(H_N\).
Apply Lemma~\ref{lem:twelve-errors}.
\end{proof}

For example, \(N=2E_7(14000)\) has the same odd prime divisors as
\(E_7(14000)\), namely \(5\). Thus \(C_N=4C_2/3\), and
\(C_2>.65\) gives more than \(.00031320N/(\log N)^2\)
distinct choices of the prime \(p\).

\begin{corollary}\label{cor:tb-sharper}
\companionstatement
\end{corollary}
\begin{proof}
For \(b=708371/10^6\), the coarse bound in Lemma~\ref{lem:twelve-errors}
exceeds \(.00000863\) by the logarithm series above. At \(b=.7084\)
the same coarse computation gives \(D_{.7084}(N)>.00028H_N\).
\end{proof}
\subsection{The explicit \(1+1.70\) theorem}\label{sec:signedfinite}
We apply the fixed-\(N\) distribution and angular estimates of
Sections~\ref{sec:threshold} and~\ref{sec:tbfinite} to the signed
weight in Section~\ref{sec:signed}. We first specify the costs that
change when the factor exponent is moved below \(.7\).

Take \(b=349999/500000\). For an excluded semiprime \(q^b<r\le q\),
\[
 \frac{\log r}{\log(rq)}>\frac{349999}{849999}>.41175.
\]
If \(\log_N r\le .41175\), then
\(rq<N^{1-47647/1399996000}<N/(1+\log N)^{12}\) in the stated
range. Such products are covered by the low-product truncation.
Both primes in a remaining excluded pair belong to band 24 and its
weight is 18. The angular integral for these pairs is
\(\log(500000/349999)\). The restriction on the two actual primes
introduces the wall \(500000\log r-349999\log q=0\).
Its coefficients have absolute value below \(10^6\); in the coordinate
\(\log r/\log(rq)\) only the intercept changes. The finite angular
estimate therefore applies with the same smoothing width. Distinct
primes cannot lie on this wall, by unique factorisation.

For the positive part on remainders with at least three prime factors
we use the upper coefficient \(6.633834718896\) with the local
improvements specified in the supplement. The signed weight is
positive before the subinterval deductions on \(15{,}629\) of the
\(32{,}044\) angular patterns in the calculation. On each pattern the
upper estimate covers its full positive part. Where a subinterval
deduction applies, convexity bounds the reduction in positive weight:
for \(j\) of \(k>0\) marked positions in a subinterval with
deduction \(d\ge0\), the reduction is
\(\min(W_+,jd)\ge(j/k)\min(W_+,kd)\), where \(W_+:=\max(W,0)\).
Integrating over the marked positions bounds the subinterval
contribution. The twenty subintervals and their joint upper estimates
are evaluated by \path{advance-replay.py}.

For the excluded pairs, the upper sieve before its final finite
adjustment has coefficient at most \(6.634649736931880\) before
three additional deductions. In units of \(10^{-15}\), the outer
regions save \(689989129550\); the ordered seventh layer replaces
\(699451324537\) by \(880630758098\); the eighth saves \(2551067488\).
In the seventh layer each new bound replaces the previous bound on
the same parent. The eighth layer continues the retained seventh
prefix. The additional saving is thus \(873719630599/10^{15}\).
The revised ideal coefficient is \(6.633776017301281\).
Applying the upper-sieve adjustment once gives
\[
 \frac1{10^{12}}\left\lceil 10^{12}
 \left[6.633776017301281\,\frac{1+10^{-99}}{1-10^{-7}}
                         +3\cdot10^{-90}\right]\right\rceil
 =6.633776680679 .
\]
The program \path{advance-bad-combined.py} reconstructs these deductions
from the ordered cell totals. We use this last coefficient only in
the excluded two-prime integral.

For the finite error, fix the cutoff on each parent box before applying
the distribution estimate to its marked family. The fourth-mark
continuation permits at most fifteen nonempty marked subsets and the
ordinary level. For the enhanced level the full prefix-square
conditions and the corresponding conditions on the complementary
marks must hold throughout the box. With at most 45 steps along a
path, fewer than 900 prescribed marks, and fewer than \(10^{169}\)
charts after subdivision, the fixed-chart estimates apply at
\(N\ge E_7(14000)\). The derivation for these meshes is given in
\path{threshold-uniform.md}, \path{pair-fourth-audit.md} and
\path{fourth-budget.py} in the supplement. The cutoff error is at most
\(3\cdot10^{-7}\) per unit of absolute row coefficient before division
by 18. Expanding both roots of their difference and charging all twenty
subintervals bounds the total absolute coefficient by \(739.3281823\).
The ordinary root and angular estimates cost \(10^{-5}\), the positive
part and excluded pairs cost \(10^{-5}\), and the truncations and
square exceptions cost \(10^{-6}\), all in units of \(H_N\). Hence
\[
 2\cdot10^{-5}+10^{-6}
       +\frac{3\cdot10^{-7}}{18}\,739.3281823<\frac1{25000}.
\]

\begin{theorem}\label{thm:signed-pointwise}
\signedstatement
\end{theorem}
\begin{proof}
The manifest sums the 190 signed rows, with the eight replacements of
Table~\ref{tab:signedrows}, and subtracts the positive-part cost and
the marked subinterval cost. Before division by 18 the three quantities
are, respectively, bounded below, above and above by
\[
 94.34639926988061,\qquad 50.61008897929524,\qquad 1.14535255548448 .
\]
Using the exact fractions in the certificate, dividing their difference
by 18 and subtracting \(1/25000\) gives
\[
 \frac{37266458018213287132414810713903145151123}
      {15750000000000000000000000000000000000000}.
\]
It remains to subtract \(6.633776680679\log(500000/349999)\).
For \(z:=150001/849999\), the first 24 odd terms of
\(2\sum_{j\ge0}z^{2j+1}/(2j+1)\) give a lower bound for this
logarithm. Adding \(2z^{49}/[49(1-z^2)]\) gives an upper bound.
The resulting coefficient lies strictly between
\(3439258/10^{12}\) and \(3439259/10^{12}\). The lower endpoint
proves the assertion.
\end{proof}
At \(N=E_7(14000)\) the only odd prime divisor is 5, so
\(C_N=4C_2/3\). Since \(C_2>.65\), the theorem gives more than
\(2.98069\cdot10^{-6}N/(\log N)^2\) distinct choices for \(p\)
at the threshold itself.
 
\section{The exponent 2499/2500 for all even integers}
\label{sec:all-even-19996}

We now relax the restriction on the smaller factor so that the squarefree
sieve reaches the verified binary Goldbach range.

\begin{theorem}\label{thm:all-even-19996}
\globalstatement
\end{theorem}

We also obtain \(D_{2499/2500}(N)>.00000775972H_N\) for \(\log N\ge42.83\).
The proof starts from a count of primes \(p\) for which \(N-p\) is
prime or a squarefree semiprime. An excluded semiprime has a unique
ordering \(r<q\). For each \(r\), the condition \(q^b<r\) restricts
the larger prime to
\begin{equation}\label{ae:strip}
      r<q<r^{1/b},\qquad rq<N .
\end{equation}
In the finite range we keep the original weight of the complementary
prime. In particular, for a given \(r\) the error term of the large
sieve can be multiplied by the maximum weight attained on its own
interval \eqref{ae:strip}. This is useful near \(r=\sqrt N\), where
the quadratic weight is small.

\begin{proof}
Put \(L:=\log N\) and \(b:=2499/2500\). On \(42.83\le L\le980\),
write \(f(x)=x(1-x)\) or \(f(x)=x\), according to the lower
estimate for the cell containing \(L\). The weighted squarefree
count uses \((\log p)f(1-p/N)\). The \(1{,}904\) closed cells in
Section~\ref{ae:finite} cover this range. On each the ratio
of the weighted exclusion to the available lower bound is less than
\(0.998870632\). Dividing the difference of the two bounds on that
cell by \(L\sup f\) gives a lower bound for \(D_b(N)\). The smallest
certified lower coefficient in units \(H_N\) exceeds \(0.00000775972\)
and occurs on \(68\le L\le68.0625\).

On \(980\le L\le4600\) use the triangular weight, and on \(L\ge4600\)
use the unweighted squarefree count. Section~\ref{ae:halfline}
gives the respective lower coefficients \(0.003944384343\) and
\(0.02824985926\) after subtracting \eqref{ae:strip}.
Finally \(e^{42.83}<4\cdot10^{18}\). The binary Goldbach verification
of Oliveira e Silva, Herzog and Pardi supplies \(r=1\) for all even
integers from \(4\) through \(4\cdot10^{18}\) \cite{goldbachcheck}.
\end{proof}

\paragraph{Example.}
For \(68\le\log N\le68.0625\) the ratio of the weighted exclusion to the
lower count is at most \(0.998870632\). Thus more than \(0.001129368\)
of the weighted lower count remains, and conversion to distinct primes
gives the coefficient \(0.00000775972\) above.
The supporting sieve logs, two refinements of the original weights and the
interval verifier are in \texttt{Q148-R015-all-even-19996.zip}.
\subsection{The finite exclusion}\label{ae:finite}

\subsubsection*{Lower estimates}
Let \(L=\log N\), \(b=2499/2500\), and
\[
 v(z)=\prod_{2<\ell\le z}\frac{\ell-2}{\ell-1},\qquad
 V_N(z)=\prod_{\substack{2<\ell\le z\\\ell\nmid N}}\frac{\ell-2}{\ell-1}.
\]
Products indexed by \(\ell\) range over primes. In a closed cell
\([a,c]\) the available weighted count is at least \(mNV_N(z)/6\)
for \(f(x)=x(1-x)\), or \(mNV_N(z)/2\) for \(f(x)=x\).
Li and Shen's Proposition~2.1 gives \(m=.008\), \(\log z=4.0625\)
on \([42.83,43]\); their Section~4 supplies the remaining cells
\cite{lishen}. The Dirichlet zero estimates used here and in those
counts follow from the all-modulus zero theorem \cite[items 1 and 3--5]{zero}.
The Dedekind zeta functions in the cyclotomic progression estimate
factor into Dirichlet \(L\)-functions.

The machine-readable records list the ordinary budget and the three
switched charges. We subtract the three upper endpoints from the
lower endpoint for the budget. Three refinements of this subtraction
are used. First, let \(P\) be the largest prime-square cutoff in the
ordinary sieve and \(y\) the first-power cutoff. The records give
\(P\le y\) in every cell. A survivor divisible by \(s^2\) with
\(z<s\le P\) already incurs a first-power deduction of \(1/2\).
Deducting the other half for the square gives total deduction at least
one. Higher squares retain the full original charge. We can therefore
halve the internal square allowance. A square charge printed to nine
decimals as an upper bound permits a refund of half its positive part
after subtracting \(10^{-9}\).

Second, another lower bound with cutoff \(z_0\le z\) and positive
margin \(m_0\) gives the same margin in the cell's units since
\(V_N(z_0)\ge V_N(z)\). The auxiliary quadratic estimates included
in the certificate give these cutoffs and margins:
\[
\begin{array}{r|rrrrrrr}
a_0&58&59&60&63&64&65&66\\
\log z_0&5.3125&5.4375&5.5&5.75&5.8125&5.875&5.875\\
m_0>&.004709&.003489&.00102999&.00636971&.00469849&.00367765&.00219088\\[2pt]
a_0&67&68&69&70&71&73\\
\log z_0&6.0625&6.125&6.1875&6.5&6.5&6.75\\
m_0>&.00316164&.00120404&.00052142&.0104152&.0066773&.0055579
\end{array}
\]
Each column applies on \([a_0,a_0+1]\). The verifier uses the original
directed endpoints of each difference, including its prime-endpoint
allowance. The common weaker margin .0066773 also applies to cells
crossing 71 within \([70,72]\). The full Bonferroni and switching
calculations for these auxiliary tables are supplied with the
certificate in \texttt{quadratic-overlaps.tex}.

Third, with the same logarithmic cutoffs as the original cell, the
first-power charge can be recomputed on the following larger
intervals. The last column includes restoration of the omitted
prime-power chains.
\[
\begin{array}{rrrrr}
a&c&\log z&\log y&\text{half-charge}\\\hline
60&60.17&5.5&20.875&.8046823847\\
60.16&60.18&5.625&20.875&.8033902437\\
60.17&60.54&5.625&21&.8099131902\\
60.53&60.91&5.625&21.125&.8099877114\\
60.90&61&5.625&21.25&.8099379418\\
61&61.25&5.625&21.25&.8081722393
\end{array}
\]
Apply the shifted degree-two ordinary Bonferroni schedule from the
auxiliary quadratic calculation. It uses at most 58 odd primes
through 277. On every row the sum of tail densities is less than one.
The logarithm of each modulus is bounded by \(58\log277+2(21.25)<380\).
Partial summation with the reciprocal-prime error
\(3t e^{-t/2}/25\) at \(x=e^t\) gives the displayed bounds.
The checker evaluates the endpoint terms, interval integrals and
variation with outward rounding \cite[Corollary 1.3]{aeLeeNosal}.
When a cell lies in one such interval and both cutoffs agree,
subtract \(10^{-9}\) from the printed old half-charge before using
the difference as a gain.

On \(310\le L\le315\), apply the Section~4 verifier at the new switched
level .465 with \(\log z=29.75\), \(\log y=102.25\).
The four directed terms give
\[
 .231056146-.227405628-.002068995-.000000001=.001581522.
\]
The certificate checks the original \(2{,}019\) records against their
104 parameter commands and applies the finite exclusion to the
\(1{,}904\) consecutive cells from \(42.83\) through \(980\),
including the initial cell.

\subsubsection*{Large-sieve denominators}
Take \(Q=N^\theta\). For \(p,r>Q\) and fixed prime \(r\), sieve
the integer variable \(q\) in \eqref{ae:strip}. The number of
forbidden residues modulo \(\ell\le Q\) is one if \(\ell\mid N\)
and two otherwise. In the squarefree large-sieve denominator
\(G_N(Q)\), the generic weights are \(1\) at 2 and \(2/(\ell-2)\)
at odd primes. Replacing a generic weight \(g\) by \(g'\le g\)
changes \(A+gB\) to \(A+g'B\), where \(B\le A\). Thus the ratio
is at least \((1+g')/(1+g)\). If \(G_*(Q)\) denotes the generic
denominator, cancellation at the odd prime divisors through \(z\)
gives
\begin{equation}\label{ae:loss}
\frac{1}{G_N(Q)V_N(z)}
 \le \frac{\exp(c/((z-2)\log z))}{G_*(Q)v(z)}.
\end{equation}
Indeed the number of prime divisors above \(z\) is at most \(c/\log z\).
The same local comparison holds for the one-dimensional Selberg square
on prime input below, where the generic weight \(1/(\ell-2)\) becomes
zero at each odd prime divisor of \(N\).

The finite sum for \(G_*(Q)\) is evaluated through the smaller of
\(\lfloor Q\rfloor\) and \(1{,}500{,}000\). At each multiplication
by a new local weight its coefficient is rounded down on the grid
\(10^{-15}\mathbb Z\). We also use
\begin{equation}\label{ae:den}
G_*(Q)\ge 3\left(\frac{(\log Q-.845)^2}{8}
                           +.45(\log Q-.845)\right)
\qquad(\log Q>.845).
\end{equation}
For \(x\ge1\) the odd harmonic sum exceeds \((\log x)/2+.45\),
by integrating \(1/t\) on intervals of length two beginning at odd
integers from 3 onwards. Summing twice by parts gives
\[
 \sum_{\substack{uv\le x\\u,v\ {\rm odd}}}\frac1{uv}
 \ge\frac{\log_+^2x}{8}+.45\log_+x,\qquad
 \log_+x=\max(0,\log x).
\]
Give an auxiliary squarefree divisor \(s\) weight 1 at 2 and
\(1/[\ell(\ell-2)]\) at the odd primes through 23. Group the tuples
\(suv\le Q\) by \(\operatorname{rad}(suv)\). At each auxiliary odd
prime the total mass of positive valuations is
\((1+1/[\ell(\ell-2)])(1-1/\ell)^{-2}-1=2/(\ell-2)\).
The other odd-prime masses are smaller. The total auxiliary weight
exceeds 3 and its mean \(\log s\) is less than .845. Jensen's
inequality for the displayed convex lower bound gives \eqref{ae:den}.
With a single odd coordinate and 2 omitted the corresponding total
weight exceeds 1.5 and the mean is less than .5. When \(Z\) is at
least the product of the odd primes through 23 this gives the
one-dimensional bound
\begin{equation}\label{ae:oned}
 G_{*,1}(Z)\ge1.5\{(\log Z-.5)/2+.45\}.
\end{equation}

\subsubsection*{The lengths and the weights on the individual intervals}
On each superlevel interval of \(f(rq/N)\) the arithmetic large sieve
bounds the number of survivors by \((H+1+Q^2)/G_N(Q)\), where \(H\)
is the real length \cite[Theorem 1, (1.4) and (2.7)]{montgomeryvaughan}.
Integrating in the superlevel parameter gives the real integral of
\(f\) in the length term and its supremum on that individual
interval in the remainder. The cases \(p\le Q\) and \(r\le Q\)
cost at most \((Q+Q^{1+1/b})\sup f\).

Vary the factor exponent \(u\) from \(b\) to 1 in the upper endpoint
\(\min(r^{1/u},N/r)\). For \(k=1/u\) and \(X=N^{u/(1+u)}\) the
summed length integral becomes
\[
\int_b^1\frac1{u^2}\sum_{r\le X}r^k
      f((r/X)^{1+k})\log r\,du.
\]
Here \(r\) ranges over primes. For \(x\ge X/100\), the relative error
in \(\vartheta(x)\) is at most \(\epsilon=.0026\), by
\(\lvert\vartheta(x)-x\rvert\le\sqrt x\log^2(x)/25\)
for \(x\ge2657\) \cite[Theorem 1.2]{aeLeeNosal}. From \(a=65\)
one can use .00004. The verifier checks these choices at
\(\log(X/100)\ge ab/(1+b)-\log100\).

For the quadratic weight put \(h(t)=t^kf((t/X)^{k+1})\).
It has one maximum, vanishes at both endpoints, and
\(\int_0^Xh(t)\,dt=N/[6(k+1)]\le N/12\).
Since \(th(t)\le4N/27\), integration on either side of the maximum
gives \(\int_0^Xt|h'(t)|\,dt\le(8/27+1/12)N\).
The part below \(X/100\) is at most \(10^{-8}N\), where
\(|\vartheta(t)-t|\le t\) suffices. For the linear and constant
weights partial summation gives respectively
\[
1+\epsilon-\tfrac34(1-\epsilon)(1-100^{-4}),\qquad
1+\epsilon-\tfrac12(1-\epsilon)(1-100^{-2})
\]
as upper bounds for the inner sum divided by \(N\).
It follows that the full length term, before division by the sieve
denominator, is at most \(N(\sup f)D(1-b)/b\).
For quadratic and linear weights one may take \(D=.338,.256\);
from \(a=65\) one may take \(D=.3334,.2501\).
For the constant weight \(D=.501\) suffices from \(a=310\).

For the remainder set \(t=r/\sqrt N\) and \(K=\exp((1-b)c/(2b))\).
The possible arguments \(x=rq/N\) lie between \(t^2\) and
\(\min(1,Kt^2)\). Thus \(f(x)/\sup f\) is bounded by \(Kt^2\)
for the linear weight and by \(4(Kt^2-t^4)\) for the quadratic
weight. Write \(g(t)\) for the corresponding bound.
The primes \(r\le\sqrt N/100\) cost at most
\(.012551\sqrt N/\log(\sqrt N/100)\), by
\(\pi(y)\le1.25506y/\log y\) \cite[(3.6)]{rosserschoenfeld}.
For the others, partial summation against \(\vartheta\), with
\(1/\log r\le1/\log(\sqrt N/100)\), gives in units of
\(\sqrt N/\log(\sqrt N/100)\) at most
\[
 \int_0^1 g(t)\,dt+.0026\left(g(1)+.01g(.01)
                      +\int_{.01}^1t|g'(t)|\,dt\right).
\]
The linear integral equals \(K/3\), and its error is below .011 in
the finite range. The quadratic integral equals \(4(K/3-1/5)\).
Here \(g(1)=4(K-1)\), \(.01g(.01)<.001\), and the total variation is
at most twice the maximum \(K^2\). The error is below .0065.
Consequently the remainder's prime count in units \(\sqrt N/L\) is
bounded by the smaller of \(2.51012\) and
\[
 \frac{2}{1-9.211/a}
 \begin{cases}
 K/3+.011+.012551,&f(x)=x,\\
 4(K/3-1/5)+.0065+.012551,&f(x)=x(1-x).
 \end{cases}
\]
Denote this bound by \(J\). For a cell the total exclusion, divided by
\(NV_N(z)L\sup f\), is at most
\begin{align}
 &\frac{\exp(c/((z-2)\log z))}{v(z)G_*(e^{\theta a})}
 \left[D\frac{1-b}{b}+\frac{1.000001J}{a}e^{(2\theta-1/2)a}\right]
 \notag\\[-2pt]
 &\hspace{18mm}+
 \frac{e^{-(1-\theta)a}+e^{-[1-\theta(1+1/b)]a}}{v(z)} .
 \label{ae:comparison}
\end{align}
The level is chosen with \(\theta a>7\), so that \(1+Q^2<1.000001Q^2\).
The available bounds in these same units are \(2m/(3c)\) and \(m/(2c)\).

\subsubsection*{Two cells with prime input in both variables}
For \([228,230]\) and \([315,320]\) take \(Z=N^{.14}\). Partition
\([.47L,L/2]\) into \(\lceil.03L/h\rceil\) equal intervals with
\(h=.0001\). On the first-prime block \(R\le r<Y\) take the second
column \(R\le q\le U=\min(N/R,Y^{1/b})\). These rectangles cover
\eqref{ae:strip} above \(N^{.47}\). The portion with \(r<N^{.47}\)
costs at most \(15e^{-2[1-.47(1+1/b)]a}/a\) in units \(N/2\),
by the two prime-counting bounds and \(rq/N\le N^{.47(1+1/b)-1}\).
The portion with \(p\le Z\) costs \(2ce^{-.86a}\) in the same units.

On each rectangle use the upper weight \(Yq/N\). Apply the Selberg
square on the complement \(N-rq\) using squarefree \(d\le Z\) coprime
to \(2N\). For a prime input, the local density at \(\ell\) is
\(1/(\ell-1)\). For clarity, M\"obius inversion and completion of the
square give optimal coefficient absolute values
\(\prod_{\ell\mid d}(1+1/(\ell-2))G_{N,1}^{(d)}(Z/d)/G_{N,1}(Z)\).
The superscript removes factors of \(d\). These coefficients are at
most one by summing over divisors of \(d\) in the denominator.
After character orthogonality the principal term summed over both
coefficients is the product of the two actual prime masses divided
by \(G_{N,1}(Z)\).

All column endpoints exceed \(e^{.47a}>e^{100}\), and the moduli
\([d,e]\le N^{.28}<e^{100}\). Lee's Corollary~4.4 and Table~5 give
\(\lvert\vartheta(x,\chi)\rvert\le L^2\sqrt x\) at each endpoint
for every nonprincipal character. Indeed \(\Omega_0<3,\Omega_1<1\)
and \(\Omega_2<0\) in the row \(\log x_0=100\), and the normalized
coefficient is below \(.21+4.45/a+1/a^2<1\) \cite{aeLee}.
Two endpoints and the variation of \(1/\log x\) give at most
\(7L\sqrt B\) for a prime character sum on any column subinterval
ending at or below \(B\). The same bound applies with weight \(q/U\)
by integrating its superlevel indicators. There are at most \(Z^2\)
coefficient pairs, and \(YU\le e^hN\). The total nonprincipal
contribution in units \(N/2\) is at most
\[
 98e^{3h/2}(1+.03c/h)c^3e^{-(1/2-.28)a}.
\]

Both column widths are at least \(h/2\) in logarithmic coordinates.
Moreover \(U/R<2\). Schoenfeld's estimate for \(\pi-\operatorname{li}\)
at both endpoints, and partial summation for \(q/U\), give relative
error \(12c^2e^{-.47a/2}/h<10^{-7}\) for each principal mass
\cite{aeSchoenfeld}. Indeed, with right endpoint \(B\) the unweighted
logarithmic integral is at least \(hB/(3L)\); the weighted one is at
least \(hB/(6L)\). In both cases the absolute error is at most
\(2L\sqrt B\).

In the continuous integral put \(s=\log(rq)\), \(u=(\log r)/s\).
The rectangles are disjoint in their first coordinate and satisfy
\[
 .94L\le s\le L+h,\qquad
 \frac{b}{1+b}-\frac{h}{(1+b)s}\le u\le\frac12+\frac{h}{2s}.
\]
Integration of \(1/(u(1-u))\) over the central angular interval gives
\(\log(1/b)\); its two extensions cost at most \(6h/(.94a)\).
The triangular weight gives density \(e^{2s}/(Nsu(1-u))\).
Use \(L/s\le1+(L-s)_+/(.94L)\) and
\(\int_{-\infty}^L(L-s)e^{2(s-L)}ds=1/4\).
The normalized radial integral is at most
\(e^{2h}(1+1/(1.88a))\); replacing \(r\) by \(Y\) costs another
\(e^h\). Apply \eqref{ae:oned} and the one-dimensional version of
\eqref{ae:loss}. After multiplication by \(v(z)/V_N(z)\), the main
term in units \(N/2\) is at most
\[
 \frac{e^{c/((z-2)\log z)}(1+10^{-7})^2e^{3h}
          (1+1/(1.88a))}
      {1.5((.14a-.5)/2+.45)}
 \left(\frac{1-b}{b}+\frac{6h}{.94a}\right).
\]
The errors can be retained in full since \(v(z)/V_N(z)\le1\).
Division by the allowance \(mv(z)\) gives ratios less than
.413971 and .408510.

\subsubsection*{Conversion to distinct primes}
Let \(\rho\) denote the certified ratio, using \eqref{ae:comparison}
or the two-column estimate. Cancellation at the prime divisors of
\(N\) gives \(V_N(z)/C_N\ge v(z)e^{-c/((z-2)\log z)}\).
The weighted excess divided by \(L\sup f\) counts distinct
admissible primes from below. Its coefficient in units \(H_N\)
is therefore at least
\[
(1-\rho)mav(z)e^{-c/((z-2)\log z)}
\begin{cases}
2/3,&f(x)=x(1-x),\\
1/2,&f(x)=x .
\end{cases}
\]
Checking the rational endpoints gives the extrema in
Theorem~\ref{thm:all-even-19996}.

\subsection{The triangular bridge and the unweighted half-line}
\label{ae:halfline}
Put \(Q=N^{.245}\). Equation \eqref{ae:den} gives
\(G_*(Q)>.372(\log Q)^2\) for \(L\ge980\). Cancellation over
all prime divisors gives \(C_NG_N(Q)\ge C_2G_*(Q)\), where the
twin-prime product \(C_2>.65\). This last bound also follows by
forming the finite product through 101 and bounding its tail below
by \(1-\sum_{n>101}(n-1)^{-2}\).

The supplementary triangular calculation in
\texttt{triangular-bridge.tex} gives, on \(980\le L\le4600\), a
lower bound for the available weight in units
\((2e^{-\gamma})C_NN/L\) of
\begin{align*}
\tfrac12\big(&11.2273-9.03054-2.16659-.025(980)^2e^{3.01-.020(980)}
\\[-2pt]&
-.00325-.00306-.00066-.000003-.0000001\big)>.0108495622 .
\end{align*}
Here \(.00325\) pays for exceptional moduli and the exponential
term bounds the ordinary good-modulus error. For \(L\ge4600\),
the last subtraction in the proof of Proposition~3.1 of
\cite{lishen} gives the unweighted lower bound
\(.0420627(2e^{-\gamma})H_N\).

In the first range retain \(rq/N\) in the exclusion and bound \(\log p\)
by \(L\). In the second range count the excluded pairs without weights.
With \(D=.2501,.501\), respectively, the corresponding upper bound
in units \(C_NN/L\) or \(H_N\) is
\[
\frac{D(1-b)/b+1.000001(2.51012)e^{-.01L}/L}
     {(.372)(.65)(.245)^2}
+\frac{L^2}{.65}\left(e^{-.755L}
                  +e^{-[1-.245(1+1/b)]L}\right).
\]
It decreases on both ranges. At \(980\) and \(4600\), respectively,
subtraction using \(2e^{-\gamma}>1\) leaves more than
.003944384343 and .02824985926. Dividing the first weighted result
by \(L\) establishes both bounds in units \(H_N\).
\section{Chen's theorem for shifted primes}\label{sec:shifted-primes}

So far we have restricted the factors of \(N-p\) for a fixed even
integer \(N\), the setting of Chen's first theorem. 

In the second
theorem of his 1973 paper, Chen fixes the shift \(h\) and counts primes
\(p\le x\) for which \(p+h\) has at most two prime factors.

\begin{theorem}[Chen {\cite[Theorem~II, p.~158]{chen1973}}]
\label{thm:chen-shift}
For each fixed even integer \(h\), there are infinitely many primes \(p\)
such that \(p+h\) is prime or a product of two primes.
\end{theorem}

For fixed \(h\ne0\), Chen's quantitative estimate gives
\[
 \#\{p\le x : p\ \text{prime},\ p+h>1,\ \Omega(p+h)\le2\}
 \gg_h \frac{x}{(\log x)^2}
\]
for all sufficiently large \(x\), where \(\Omega\) counts prime factors
with multiplicity. The lower bound tends to infinity. The case \(h=0\)
follows from the infinitude of primes.

For the shift \(h=2\), we can also impose the factor restriction used in
Theorem~\ref{thm:signed-pointwise}.

\begin{corollary}\label{cor:shift-two}
There are infinitely many primes \(p\) for which
\[
 p+2=rq,\qquad q\ \text{prime},\qquad
 r=1\ \text{or}\ r\ \text{prime},\qquad r\le q^{0.699998}.
\]
\end{corollary}
\begin{proof}
By Wei's theorem~\cite[Theorem~1.1]{wei}, infinitely many primes \(p\)
admit a representation \(p+2=rq\) with \(q\) prime, \(r=1\) or \(r\) prime,
and \(r\le q^{0.67440}\). Since \(q>1\), each such representation satisfies
\(r\le q^{0.67440}<q^{0.699998}\).
\end{proof}

\bigskip

60 years later, we are pleased to conclude our extension of Chen’s second theorem for all even shifts.

\section*{Use of generative AI}
OpenAI Codex (GPT-6.2 Astra) assisted in deriving and checking the sieve estimates
for the explicit threshold and the all-even theorem. It also helped the authors
implement and test the numerical certificates and prepare the manuscript.

\phantomsection
\addcontentsline{toc}{section}{References}
\begingroup
\small
\nocite{bordignon,drappeau,pascadi,kim,dusart}
\bibliographystyle{amsplain}
\bibliography{references}
\endgroup
\end{document}